\documentclass[11pt,reqno]{amsart}
\usepackage{amsmath,amssymb}
\newcommand{\emailtype}{\ttfamily}
\IfFileExists{t1lmtt.fd}{%
  \usepackage[T1,OT1]{fontenc}
  \renewcommand{\emailtype}{\fontencoding{T1}\fontfamily{lmtt}\selectfont}%
}{}
\usepackage[paperwidth=8.5in,paperheight=11in,textwidth=6.32in,textheight=9.06in,centering,headsep=16pt]{geometry}
\usepackage{color}
\IfFileExists{hyperref.sty}{%
  \usepackage{hyperref}
  \hypersetup{pdfborder={0 0 0},colorlinks=false,
    pdfauthor={Kaixin Deng, Mingtao Hu and Senping Luo},
    pdfkeywords={High spots, ice-fishing problem, capillary-gravity waves, Riesz potential},
    pdftitle={Where Is the Highest Point of a Water Wave?}}%
}{}
\providecommand{\href}[2]{#2}

\definecolor{crest}{rgb}{0,0.43529,0.47451}
\definecolor{trough}{rgb}{0.16471,0.25490,0.39608}
\definecolor{warm}{rgb}{0.63922,0.29804,0.08627}
\makeatletter
\def\WavePaths#1{
}
\ifx\pdfoutput\undefined\else
  \ifnum\pdfoutput>0
    \def\WavePaths#1{\pdfliteral{q #1 Q}}
  \fi
\fi
\def\wave@driver{luatex.def}
\ifx\Gin@driver\wave@driver
  \def\WavePaths#1{\pdfextension literal{q #1 Q}}
\fi
\def\wave@driver{xetex.def}
\ifx\Gin@driver\wave@driver
  \def\WavePaths#1{}
\fi
\def\wave@driver{dvipdfmx.def}
\ifx\Gin@driver\wave@driver
  \def\WavePaths#1{}
\fi
\makeatother
\newtheorem{theorem}{Theorem}
\newtheorem{lemma}{Lemma}[section]
\newtheorem{proposition}[lemma]{Proposition}
\numberwithin{equation}{section}
\newcommand{\R}{\mathbb R}
\newcommand{\norm}[1]{\lVert #1\rVert}

\newcommand{\K}{\mathcal K}
\newcommand{\D}{\mathbb D}
\newcommand{\dd}{\,d}

\allowdisplaybreaks[2]
\makeatletter
\renewcommand{\@settitle}{\begin{center}\normalfont\Large\bfseries\@title\end{center}}
\makeatother
\begin{document}
\title{Where Is the Highest Point of a Water Wave?}
\author[Kaixin Deng]{Kaixin Deng}
\author[Mingtao Hu]{Mingtao Hu}
\author[Senping Luo]{Senping Luo}
\address[K.~Deng, M.~Hu and S.~Luo]{School of Mathematics and Statistics,
Jiangxi Normal University, Nanchang 330022, China}
\email[K.~Deng]{\href{mailto:Dengkaixin1999@163.com}{\emailtype Dengkaixin1999@163.com}}
\email[M.~Hu]{\href{mailto:mingtaohu_math@163.com}{\emailtype mingtaohu\_math@163.com}}
\email[S.~Luo]{\href{mailto:luosp1989@163.com}{\emailtype luosp1989@163.com}}
\date{}
\renewcommand{\subjclassname}{\textup{2020} Mathematics Subject Classification}
\begin{abstract}
Willis, Tan, Hohenegger and Osting \cite[Section~6, p.~1331]{WTHO}
conjectured that for sufficiently small Bond numbers the fundamental
standing wave reaches its maximum on the boundary of the opening in
an ice sheet. We prove this conjecture for a circular opening.
The highest point is unique. It lies on the rim for $0<B\le B_*$
and in the interior for $B>B_*$, where $B$ is the Bond number.
For the first angular mode we prove their fixed point inequalities
and confirm their prediction $B_*=4.6346167\cdots$
\cite[Numerical Observation~5.2 and Table~4, p.~1329]{WTHO}.
The second derivative of the radial profile has at most one zero away
from the center and changes sign at the rim exactly once as $B$ increases.
As $B\downarrow B_*$, we determine the limiting shape of the crest and
show that its distance from the rim is asymptotic to a positive
constant times $(B-B_*)/|\log(B-B_*)|$.
\end{abstract}
\maketitle

\section{Introduction and main result}

A rigid horizontal sheet of ice has a circular opening of radius $R$.
Water fills the half-space below the sheet. Although the water
beneath the ice moves, only the surface in the opening is free to
oscillate. Consider a standing wave of the lowest positive frequency. At the instant of greatest displacement, where
is the highest point of the free surface? We call this point a
\emph{high spot}. Half a period later the crest and trough exchange places.

We assume that the water is incompressible and inviscid, the motion
is irrotational and the oscillations are small. The contact line
moves freely along the vertical edge of the opening. The surface
meets the edge at a right angle, so its radial derivative vanishes
there. Does the surface rise all the way to the rim, or does it
attain its maximum in the interior?

Gravity penalizes the displacement of the surface and surface
tension penalizes its slope. Let $\rho$ denote the density of the
fluid, $g$ the gravitational acceleration and $\sigma>0$ the surface
tension. The relative strength of the two effects is measured by
the Bond number
\[
          B=\frac{\rho g R^2}{\sigma}.
\]
Thus $B$ is the square of the radius measured in units of the
capillary length $\sqrt{\sigma/(\rho g)}$. For a given fluid, $B$
increases with the radius of the opening.

We use $R$ and $\sqrt{R/g}$ as units of length and time. Write
$\D=\{x\in\R^2:|x|<1\}$. Let $u(x)$ denote the vertical displacement from
equilibrium at this instant. The fundamental mode minimizes the
quotient below among mean-zero functions with square-integrable
first derivatives.
\begin{equation}\label{quotient}
 \lambda(B)=
 \min_{\substack{u\in H^1(\D)\setminus\{0\}\\ \int_{\D}u\dd x=0}}
 \frac{\displaystyle\int_{\D}\big(|\nabla u|^2+B u^2\big)\dd x}
 {\displaystyle\int_{\D}u\,\K u\dd x},
 \qquad
 \K u(x)=\frac1{2\pi}\int_{\D}\frac{u(y)}{|x-y|}\dd y .
\end{equation}
Here $\lambda(B)=B\omega^2$, where $\omega$ is the dimensionless angular
frequency. The numerator is proportional to the sum of the
capillary and gravitational potential energies. The denominator
accounts for the kinetic energy of the fluid in the whole half-space.
The mean-zero condition says that the volumes displaced above and
below the equilibrium plane are equal. We derive \eqref{quotient}
in Section~\ref{sec:lift}.

For a circular opening without surface tension, Kozlov and Kuznetsov
\cite[Propositions~3 and~4]{KoK04} identified the first angular harmonic
as the fundamental mode and derived its logarithmic expansion at the
rim. Kulczycki and Kuznetsov \cite[Theorem~3.2]{KK} used this expansion
to show that the highest point lies in the interior.
Tan, Hohenegger and Osting \cite{THO} developed a variational
theory of sloshing with surface tension. Willis, Tan, Hohenegger
and Osting \cite{WTHO} located the high spot numerically for a
circular opening and an infinite strip. Their calculations suggest
a transition. As the radius increases, can the highest point move
from the rim to the interior? Can this happen more than once?

The sign of the curvature at the rim gives only local information.
There could be a higher crest in the interior, or two interior
crests could have the same height. To rule out both possibilities,
we show that the radial second derivative has at most one zero in $(0,1]$.

\begin{theorem}\label{main}
For each $B>0$ the fundamental eigenspace in \eqref{quotient} has
dimension two. Up to rotation and positive scaling, every nonzero
real mode has the polar form
\[
 u(r,\theta)=h_B(r)\cos\theta,\qquad h_B(0)=0,\quad
 h_B(r)>0\quad(0<r\le1),\quad h_B(1)=1,\quad h_B'(1)=0 .
\]
The radial curvature at the rim, $C(B)=h_B''(1)$, has a unique
zero $B_*\in(8/3,7)$. We have $C'(B)>1/60$ for $0<B\le7$.
\begin{equation}\label{numerical}
 \text{Numerically,}\quad B_*=4.6346167\cdots
\end{equation}
The curvature has the sign of $B-B_*$. The high spot is unique.
\begin{enumerate}
\item If $0<B\le B_*$, then $h_B'>0$ and $h_B''<0$ on $(0,1)$.
The high spot is $(1,0)$.
\item If $B>B_*$, there are unique radii
$0<r_B<s_B<1$ such that $h_B'(r_B)=0$ and $h_B''(s_B)=0$.
The high spot $(r_B,0)$ is nondegenerate and $h_B'''(s_B)>0$.
Moreover,
\[
 \begin{array}{ll}
 h_B'>0\ \text{on }(0,r_B), & h_B'<0\ \text{on }(r_B,1),\\
 h_B''<0\ \text{on }(0,s_B),& h_B''>0\ \text{on }(s_B,1).
 \end{array}
\]
The quotient $h_B'(r)/[(r_B-r)(1-r)]$, extended by continuity,
is strictly increasing on $[0,1]$. With $d_B=1-r_B$, we have
\begin{equation}\label{sharp}
 \frac{1-s_B}{d_B}<\frac12,\qquad
 0<\frac{h_B(r_B)-1}{C(B)d_B^2}<\frac16 .
\end{equation}
Both upper bounds are sharp.
\end{enumerate}

\noindent Furthermore, at inward distance $s$ from the rim we have
\begin{equation}\label{edge}
 h_B(1-s)-1=\frac{C(B)}2s^2-\frac{\lambda(B)}{6\pi}s^3\log\frac1s+O(s^3)
\end{equation}
as $s\downarrow0$, uniformly for $B$ near $B_*$. The distance from
the crest to the rim satisfies
\begin{equation}\label{detachment}
 d_B\sim\frac{2\pi C'(B_*)}{\lambda(B_*)}
                  \frac{B-B_*}{|\log(B-B_*)|}
                    \qquad(B\downarrow B_*).
\end{equation}
In the same limit,
\begin{equation}\label{profile}
 \frac{h_B(1-d_B x)-1}{C(B)d_B^2}
 =\frac{x^2}{2}-\frac{x^3}{3}
    +\frac{x^3}{3\log(1/d_B)}\left(\log x-\frac13\right)
    +O\!\left(\frac{1}{\log^2(1/d_B)}\right)
\end{equation}
in $C^2$ on each compact subinterval of $[0,\infty)$, with $x^3\log x=0$ at $x=0$.
\end{theorem}

\smallskip\noindent\textit{The conjecture and the numerical predictions.}
Willis, Tan, Hohenegger and Osting \cite[Section~6, p.~1331, last paragraph]{WTHO}
conjectured that for every opening the high spot lies on the boundary
for all sufficiently small Bond numbers. For the disk, Theorem~\ref{main}
gives the exact range $0<B\le B_*$. For the first angular mode they
observed no interior critical radius for $1\le B<B_*$
\cite[Remark~5.4, p.~1329]{WTHO}. We prove this for $0<B\le B_*$,
including the threshold, and prove uniqueness of the interior critical
radius for $B>B_*$.

At $(1,0)$ the potential $\K u$ equals $(1+B-C(B))/\lambda(B)$,
as we show in Section~\ref{sec:rim}. Since $\lambda(B)=B\omega^2$, the
modified map in \cite[(5.1), p.~1328]{WTHO} sends $1/B$ to
\[
 \frac{(1+B-C(B))/B-1-\alpha/B}{1-\alpha}
       =\frac1B+\frac{C(B)}{B(\alpha-1)}\qquad(\alpha>1).
\]
The image exceeds the argument below $1/B_*$ and is smaller above $1/B_*$.
Thus $1/B_*<1$ is the unique positive fixed point. This proves
\cite[Numerical Observation~5.2]{WTHO} and verifies the hypothesis of
\cite[Theorem~5.3]{WTHO} for this mode. Section~\ref{sec:rim} justifies both
rounded values $4.63462$ and $4.6346167$ in \cite[Figure~2(b) and Table~4]{WTHO}.
The classification uses neither value.

\smallskip\noindent\textit{The shape of the wave.}
At $B=B_*$ the first two radial derivatives vanish at the rim.
By \eqref{edge}, the surface falls as we move inward. For $B>B_*$
the positive quadratic term makes it rise.
In \eqref{profile} the rim is at $x=0$ and the crest at $x=1$.
The limiting cubic has an inflection point at $1/2$ and a maximum
of $1/6$ at $1$, giving the constants in \eqref{sharp}.

\begin{figure}[tbp]
\centering
\begingroup
\small\setlength{\unitlength}{1bp}%
\begin{picture}(270.342,117.175)
\put(0,0){\WavePaths{%
0.89 0.9379 0.9422 rg
87.1246 46.458 m 87.1246 70.4112 67.7072 89.8286 43.754 89.8286 c 19.8008 89.8286 0.3834
70.4112 0.3834 46.458 c 87.1246 46.458 l f
0.9165 0.9255 0.9396 rg
0.3834 46.458 m 0.3834 22.5048 19.8008 3.0874 43.754 3.0874 c 67.7072 3.0874 87.1246
22.5048 87.1246 46.458 c 0.3834 46.458 l f
0.4153 0.4784 0.5773 RG 0.3985 w
[ 2.98883 1.99255 ] 0 d
0.3834 46.458 m 87.1246 46.458 l S
0.1647 0.2549 0.3961 RG 0.7671 w
[] 0 d
87.1246 46.458 m 87.1246 70.4112 67.7072 89.8286 43.754 89.8286 c 19.8008 89.8286 0.3834
70.4112 0.3834 46.458 c 0.3834 22.5048 19.8008 3.0874 43.754 3.0874 c 67.7072 3.0874
87.1246 22.5048 87.1246 46.458 c S
0.1647 0.2549 0.3961 RG 0.6974 w
43.754 7.9063 m 43.754 81.6515 l S
0.1647 0.2549 0.3961 rg
43.754 84.06 m 42.4215 80.7144 l 43.754 81.8258 l 45.0865 80.7144 l 43.754 84.06 l f
0.1647 0.2549 0.3961 RG 0.6974 w
43.754 84.06 m 42.4215 80.7144 l 43.754 81.8258 l 45.0865 80.7144 l 43.754 84.06 l S
1 1 1 rg
46.3443 3.0874 m 46.3443 4.518 45.1846 5.6778 43.754 5.6778 c 42.3234 5.6778 41.1637
4.518 41.1637 3.0874 c 41.1637 1.6568 42.3234 0.4971 43.754 0.4971 c 45.1846 0.4971
46.3443 1.6568 46.3443 3.0874 c f
0.1647 0.2549 0.3961 RG 0.9963 w
46.3443 3.0874 m 46.3443 4.518 45.1846 5.6778 43.754 5.6778 c 42.3234 5.6778 41.1637
4.518 41.1637 3.0874 c 41.1637 1.6568 42.3234 0.4971 43.754 0.4971 c 45.1846 0.4971
46.3443 1.6568 46.3443 3.0874 c S
0 0.4353 0.4745 rg
46.7428 89.8286 m 46.7428 91.4793 45.4047 92.8174 43.754 92.8174 c 42.1033 92.8174
40.7652 91.4793 40.7652 89.8286 c 40.7652 88.1779 42.1033 86.8397 43.754 86.8397 c
45.4047 86.8397 46.7428 88.1779 46.7428 89.8286 c f
}}%
\put(0,0){\WavePaths{%
0.89 0.9379 0.9422 rg
269.9615 46.458 m 269.9615 70.4112 250.5441 89.8286 226.5909 89.8286 c 202.6377 89.8286
183.2203 70.4112 183.2203 46.458 c 269.9615 46.458 l f
0.9165 0.9255 0.9396 rg
183.2203 46.458 m 183.2203 22.5048 202.6377 3.0874 226.5909 3.0874 c 250.5441 3.0874
269.9615 22.5048 269.9615 46.458 c 183.2203 46.458 l f
0.4153 0.4784 0.5773 RG 0.3985 w
[ 2.98883 1.99255 ] 0 d
183.2203 46.458 m 269.9615 46.458 l S
0.1647 0.2549 0.3961 RG 0.7671 w
[] 0 d
269.9615 46.458 m 269.9615 70.4112 250.5441 89.8286 226.5909 89.8286 c 202.6377 89.8286
183.2203 70.4112 183.2203 46.458 c 183.2203 22.5048 202.6377 3.0874 226.5909 3.0874 c
250.5441 3.0874 269.9615 22.5048 269.9615 46.458 c S
0.1647 0.2549 0.3961 RG 0.6974 w
226.5909 23.7805 m 226.5909 65.7773 l S
0.1647 0.2549 0.3961 rg
226.5909 68.1858 m 225.2584 64.8403 l 226.5909 65.9517 l 227.9234 64.8403 l 226.5909
68.1858 l f
0.1647 0.2549 0.3961 RG 0.6974 w
226.5909 68.1858 m 225.2584 64.8403 l 226.5909 65.9517 l 227.9234 64.8403 l 226.5909
68.1858 l S
0.1647 0.2549 0.3961 RG 0.6974 w
226.5909 14.993 m 226.5909 8.1463 l S
0.1647 0.2549 0.3961 rg
226.5909 5.7378 m 227.9234 9.0834 l 226.5909 7.972 l 225.2584 9.0834 l 226.5909 5.7378 l f
0.1647 0.2549 0.3961 RG 0.6974 w
226.5909 5.7378 m 227.9234 9.0834 l 226.5909 7.972 l 225.2584 9.0834 l 226.5909 5.7378 l S
0.1647 0.2549 0.3961 RG 0.6974 w
226.5909 88.1278 m 226.5909 81.2811 l S
0.1647 0.2549 0.3961 rg
226.5909 78.8726 m 227.9234 82.2182 l 226.5909 81.1068 l 225.2584 82.2182 l 226.5909
78.8726 l f
0.1647 0.2549 0.3961 RG 0.6974 w
226.5909 78.8726 m 227.9234 82.2182 l 226.5909 81.1068 l 225.2584 82.2182 l 226.5909
78.8726 l S
1 1 1 rg
229.1812 18.9616 m 229.1812 20.3922 228.0215 21.5519 226.5909 21.5519 c 225.1603 21.5519
224.0006 20.3922 224.0006 18.9616 c 224.0006 17.531 225.1603 16.3712 226.5909 16.3712 c
228.0215 16.3712 229.1812 17.531 229.1812 18.9616 c f
0.1647 0.2549 0.3961 RG 0.9963 w
229.1812 18.9616 m 229.1812 20.3922 228.0215 21.5519 226.5909 21.5519 c 225.1603 21.5519
224.0006 20.3922 224.0006 18.9616 c 224.0006 17.531 225.1603 16.3712 226.5909 16.3712 c
228.0215 16.3712 229.1812 17.531 229.1812 18.9616 c S
0 0.4353 0.4745 rg
229.5797 73.9544 m 229.5797 75.6051 228.2416 76.9432 226.5909 76.9432 c 224.9402 76.9432
223.6021 75.6051 223.6021 73.9544 c 223.6021 72.3037 224.9402 70.9656 226.5909 70.9656 c
228.2416 70.9656 229.5797 72.3037 229.5797 73.9544 c f
}}%
\put(0,0){\WavePaths{%
0.4988 0.5529 0.6377 RG 0.3985 w
[] 0 d
105.8336 46.458 m 160.4657 46.458 l S
0.4988 0.5529 0.6377 rg
163.9438 46.458 m 158.9184 48.349 l 160.5654 46.458 l 158.9184 44.567 l 163.9438 46.458
l f
0.4988 0.5529 0.6377 RG 0.3985 w
163.9438 46.458 m 158.9184 48.349 l 160.5654 46.458 l 158.9184 44.567 l 163.9438 46.458
l S
}}%
\put(17.883,106.731){$0<B\le B_*$}%
\put(11.36,61.585){\color{crest}$u>0$}%
\put(11.36,25.301){\color{trough}$u<0$}%
\put(48.585,35.207){$0$}%
\put(53.452,90.162){$1$}%
\put(209.85,106.731){$B>B_*$}%
\put(194.195,61.585){\color{crest}$u>0$}%
\put(194.195,25.301){\color{trough}$u<0$}%
\put(231.42,35.207){$0$}%
\put(233.412,72.557){$r_B$}%
\put(110.318,53.282){$B$ increases}%
\end{picture}%
\endgroup
\caption{Top view with $\theta=0$ pointing upward. The filled and
open points mark the crest and trough. The arrows in each disk show
increasing elevation. The dashed diameter is the nodal line.
The position of $r_B$ is schematic.}\label{fig:spots}
\end{figure}
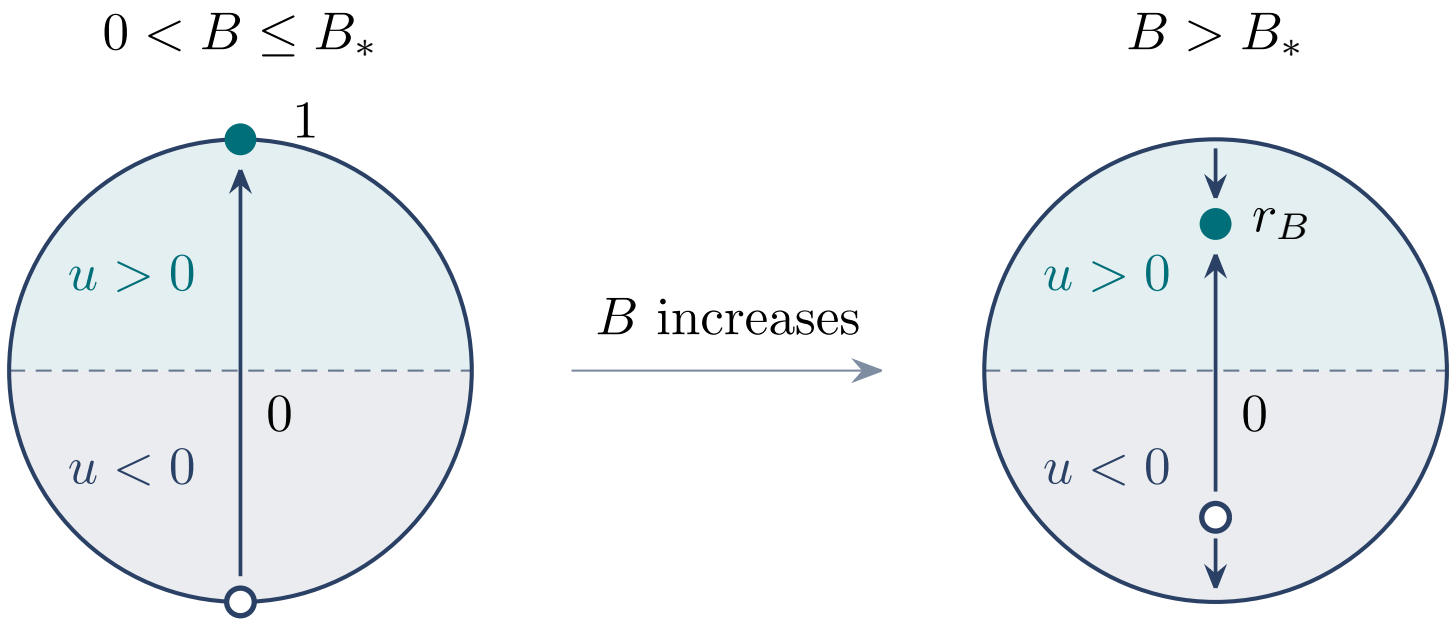

The crest and trough lie on the diameter perpendicular to the nodal
line (Figure~\ref{fig:spots}). For $B>B_*$ they are the only interior
critical points, and the highest point on the rim is a saddle.

The critical radius $R_*=\sqrt{B_*\sigma/(\rho g)}$ is about $2.153$
capillary lengths. For $R\le R_*$ a measurement at the rim gives the
full amplitude. For $R>R_*$ the crest lies $R d_B$ from the rim and
is $h_B(r_B)$ times as high as the highest point on the rim.

By \eqref{detachment}, $R d_B=o(R-R_*)$ as $R\downarrow R_*$.
Thus $R_*<Rr_B<R$ just above the transition. The crest lies inside
the enlarged opening but outside the original critical circle.

For sloshing in a half-space see \cite{HTW,KoK}. Troesch \cite{Troesch}
used Kelvin inversion to bound the frequencies for disks and strips.
Kulczycki and Kwa\'snicki \cite{KKw} proved directional monotonicity
in bounded convex axially symmetric containers under John's condition.
The condition fails here since the water extends beyond the
vertical cylinder over the opening.
See \cite{KKS} for numerical results in axially symmetric containers
and \cite{KM} for planar examples with several interior high spots.

\smallskip\noindent\textit{Outline of the proof.}
In Section~\ref{sec:lift} we derive the radial equation for the first
angular mode. In Section~\ref{sec:representation} we show that $h_B''$
has at most one zero in $(0,1]$. In Section~\ref{sec:crossing} we prove
that $C(B)$ changes sign once and determine how the crest leaves the
rim. Section~\ref{sec:rim} proves \eqref{numerical} by rational inequalities.

\section{The fundamental mode and the four-dimensional ball}\label{sec:lift}

We derive the variational problem for $B>0$ and determine the angular
dependence of all minimizers. Since \eqref{quotient} also makes
sense at $B=0$, we include this case.

\subsection{Elimination of the velocity potential}
For $B>0$ we write the elevation and the velocity potential as
$u(x)\sin(\omega t)$ and $\Phi(x,z)\cos(\omega t)$, respectively. Then
$\Phi$ is harmonic for $z<0$. The linearized equations are
\[
 \partial_z\Phi(x,0)=\omega u(x)\quad\text{a.e.\ in }\R^2,\quad
 u(x)-B^{-1}\Delta u(x)=\omega\Phi(x,0)\quad(x\in\D),\quad
 \partial_r u=0\quad\text{on }\partial\D .
\]
In the first equation we extend $u$ by zero, since the vertical
velocity vanishes under the ice. The second equation balances pressure,
gravity and surface tension. The last imposes orthogonal contact
\cite{THO,WTHO}.

With the Fourier convention
$\widehat u(\xi)=\int_{\R^2}e^{-ix\cdot\xi}u(x)\dd x$, Laplace's equation becomes $\partial_z^2\widehat\Phi=|\xi|^2\widehat\Phi$.
For $\xi\ne0$ the decaying solution with the prescribed vertical
derivative is
\[
 \widehat\Phi(\xi,z)=\omega\,\frac{e^{|\xi|z}}{|\xi|}\widehat u(\xi).
\]
At $z=0$ this gives $\Phi(x,0)=\frac{\omega}{2\pi}\int_{\D}u(y)|x-y|^{-1}\dd y$
up to an additive constant. Indeed, $|\xi|^{-1}$ is the Fourier transform of
$1/(2\pi|x|)$ by the Gaussian integral in Section~\ref{sec:representation}.
Testing the second equation against functions of mean zero eliminates
the constant and gives \eqref{quotient}. Conversely, we choose the
constant so that both sides have the same mean. By Green's formula
the kinetic energy integral
$\int_{\R^2\times(-\infty,0)}|\nabla\Phi|^2\dd x\dd z$ equals
$\omega^2\int_{\D}u\,\K u\dd x$.

For the zero extension of $u$ the same calculation yields
\begin{equation}\label{fourier}
 \int_{\D}u\,\K u\dd x=\frac{1}{(2\pi)^2}
    \int_{\R^2}\frac{|\widehat u(\xi)|^2}{|\xi|}\dd\xi>0
       \qquad (u\ne0).
\end{equation}
The integral near zero is finite since $u\in L^1(\D)$.
The kernel is symmetric and its integral in either variable is
at most $2$. Hence $\K$ is bounded on $L^2(\D)$ by Cauchy--Schwarz.
We normalize the denominator of \eqref{quotient} to one. By
Poincar\'e's inequality a minimizing sequence is bounded in
$H^1(\D)$ even for $B=0$. A subsequence converges weakly in
$H^1(\D)$ and strongly in $L^2(\D)$. Its limit minimizes \eqref{quotient}
by weak lower semicontinuity.

We expand $u$ in sines and cosines of the polar angle. Invariance
under rotations and reflections gives orthogonality of distinct modes
for both forms. Thus the quotient is a weighted average of the quotients
of the nonzero modes. We show that the minimum in the first mode is
strictly smaller than in any other mode.

\subsection{Why four dimensions appear}
For $u(r,\theta)=h(r)\cos\theta$, denote the radial factor of $\K u$ by $Kh$.
Its value at $r$ is $\int_0^1 K(r,s)h(s)\,s\dd s$.
Integrating in $\theta$ and dividing by $\pi$ gives the mass and energy forms
\[
 M(h,w)=\int_0^1 h w r\dd r,\qquad
 E(h,w)=\int_0^1\left(h'w'+\frac{hw}{r^2}\right)r\dd r .
\]
The substitution $h(r)=rv(r)$ eliminates the term $h/r^2$ from the
differential equation. For $r>0$ we have
\[
 h''+\frac{h'}r-\frac{h}{r^2}
             =r\left(v''+\frac3r v'\right).
\]
The expression in parentheses is the radial Laplacian in four
dimensions. Let $r=|X|$, where $X=(X_1,X_2,X_3,X_4)\in\R^4$. Differentiating
$\partial_{X_i}v=v'(r)X_i/r$ and summing, we obtain
\begin{equation}\label{radial-lap}
 \Delta v=\sum_{i=1}^4\partial_{X_i}^2v
      =v''(r)+\frac3r v'(r)=\frac{(r^3v'(r))'}{r^3}.
\end{equation}
We use $\Delta$ in the indicated variables. Only the radial equation
involves the four-dimensional ball. The fluid occupies a
three-dimensional half-space.

Let $\mathbb B^4$ be the unit ball in $\R^4$. For real radial
functions we use the inner product and norm
\[
 \langle v,w\rangle=\int_0^1 v(r)w(r)\,r^3\dd r,\qquad
 \|v\|^2=\langle v,v\rangle .
\]
Thus $\langle v,w\rangle$ is the integral of $vw$ over $\mathbb B^4$
divided by $2\pi^2$, the area of its boundary. For $r=|X|>0$, define
$Pv$ by the first integral below. We shall use its radial form on the right.
\begin{equation}\label{potential}
 Pv(X)=\frac1{4\pi^2}\int_{\mathbb B^4}\frac{v(|Y|)}{|X-Y|^3}\dd Y
      =\frac1r\int_0^1 K(r,s)v(s)s^2\dd s .
\end{equation}
For bounded $v$ the value at $X=0$ is $\frac12\int_0^1v(s)\dd s$.
With $h(r)=rv(r)$ we have
\begin{equation}\label{lift}
 K h=rPv,\qquad M(h,h)=\norm v^2,\qquad
 E(h,h)=v(1)^2+\int_0^1 (v')^2r^3\dd r .
\end{equation}
The first identity is Bochner's relation for a harmonic polynomial
of degree one and the Riesz potential of order one in the plane.
See Dyda, Kuznetsov and Kwa\'snicki \cite[Proposition~3(i)]{DKK}.
For $r\ne s$, \eqref{quotient} and integration by parts give
\[
 K(r,s)=\frac1\pi\int_0^\pi\frac{\cos\theta}{\sqrt{r^2+s^2-2rs\cos\theta}}\dd\theta
 =\frac{rs}{\pi}\int_0^\pi\frac{\sin^2\theta}{(r^2+s^2-2rs\cos\theta)^{3/2}}\dd\theta .
\]
Multiplying by $s^2v(s)$ and integrating over $0<s<1$ gives
\eqref{potential} and $Kh=rPv$ by polar coordinates in $\R^4$,
since the unit sphere in $\R^3$ has area $4\pi$. In particular,
\[
 \langle v,Pw\rangle=\int_0^1\!\int_0^1 K(r,s)v(r)w(s)r^2s^2\dd s\dd r .
\]
Integrating $(r^2v^2)'$ gives the last identity in \eqref{lift}. By density, $v\mapsto rv$ is an
isometry for the squared norms $v(1)^2+\|v'\|^2+\|v\|^2$ and $E(h,h)+M(h,h)$.
Its range is closed and contains the first cosine amplitude of every
polynomial on the disk, since each such amplitude is $r$ times a polynomial
in $r^2$. These amplitudes are dense by polynomial approximation in
$C^1(\overline{\D})$ and the density of smooth functions in $H^1(\D)$.

\begin{lemma}\label{gaps}
For radial $v\in H^1(\mathbb B^4)$ we have
\[
 v(1)^2+\norm{v'}^2\ge\frac{10}{3}\norm v^2 .
 \qquad
 \text{If }v(1)=0,\quad \norm{v'}^2\ge13\norm v^2 .
\]
\end{lemma}
\begin{proof}
For $\alpha=10/3$ or $13$, set
\[
 p(r)=1-\frac{\alpha r^2}8+\frac{\alpha^2r^4}{192}
                  -\frac{\alpha^3r^6}{9216}.
\]
Since $p'(r)=-\alpha r\big((\alpha r^2-16)^2+128\big)/1536$,
we have $p(r)\ge p(1)\ge155/9216>0$ on $[0,1]$.
By \eqref{radial-lap},
$\Delta r^{2j}=4j(j+1)r^{2j-2}$, so
$-\Delta p-\alpha p=\alpha^4r^6/9216\ge0$.
For $\alpha=10/3$, direct substitution also gives $p'(1)+p(1)>0$.
Writing $v=p(v/p)$ and integrating by parts, we obtain both estimates from
\[
 \norm{v'}^2-\alpha\norm v^2
 =\int_0^1\left[p^2\left|\left(\frac vp\right)'\right|^2+
       \frac{-\Delta p-\alpha p}{p}v^2\right]r^3\dd r
       +\frac{p'(1)}{p(1)}v(1)^2 . \qedhere
\]
\end{proof}

\subsection{A chord formula}
We compute the potential of $(1-r^2)^j$ for $j=0,1,2$. For a chord
through $(r,0,0,0)$ let $u$ be the cosine of the smaller angle
between the chord and the first axis. Its half-length is $\sqrt{1-r^2(1-u^2)}$.
In polar coordinates about $(r,0,0,0)$ the Jacobian cancels the
kernel in \eqref{potential}. We pair opposite rays and integrate along
each chord. To average over directions we integrate over $0\le u\le1$
with weight $4\sqrt{1-u^2}/\pi$. Thus for $0<r\le1$,
\begin{equation}\label{chord}
 \frac1r\int_0^1 K(r,s)(1-s^2)^j s^2\dd s
 =\frac2\pi\int_0^1(1-t^2)^j\dd t
  \int_0^1\big(1-r^2(1-u^2)\big)^{j+1/2}\sqrt{1-u^2}\dd u .
\end{equation}
The integral in $t$ equals $1,2/3,8/15$ for $j=0,1,2$, respectively.
For $v(r)=(1-r^2)^i$ and $w(r)=(1-r^2)^j$,
we integrate first along the chords and then over the three perpendicular coordinates.
This gives
\[
 \langle v,Pw\rangle=\frac2\pi\int_0^1(1-s^2)^i\dd s\int_0^1(1-t^2)^j\dd t
             \int_0^1 u^2(1-u^2)^{i+j+1}\dd u .
\]
Evaluating these integrals and setting $j=0$, $r=1$ in \eqref{chord}, we obtain
\begin{equation}\label{moments}
 \begin{gathered}
 \pi\left(\int_0^1\!\int_0^1 K(r,s)(1-r^2)^i(1-s^2)^j r^2s^2\dd s\dd r\right)_{i,j=0}^1
 =\begin{pmatrix}4/15&32/315\\32/315&128/2835\end{pmatrix},\\
 \pi\int_0^1 K(1,s)s^2\dd s=2\int_0^1 u\sqrt{1-u^2}\dd u=\frac23 .
 \end{gathered}
\end{equation}

\subsection{Selection of the first angular harmonic}
The trial profile $r(5-2r^2)/3$ has energy $35/27$, mass
$41/108$ and interaction $10772/(25515\pi)$ by
\eqref{lift} and \eqref{moments}. Thus
\begin{equation}\label{upper}
                   \lambda(B)<\frac{29}{3}+\frac{17}{6}B .
\end{equation}
We first exclude the radial sector. For a radial $u$ of zero mean put
$w(r)=-r^{-1}\int_0^r u(s)s\dd s$. Then $w(1)=0$ and
$w'+w/r=-u$. Cauchy--Schwarz gives
$|w(r)|^2\le\frac12\int_0^r u(s)^2s\dd s$, so $w(r)\to0$ as
$r\downarrow0$. We integrate the square of $w'+w/r$ up to $1$.
Letting the lower endpoint tend to zero, we obtain $E(w,w)=M(u,u)$. In particular,
the radial vector field $w(|x|)x/|x|$ belongs to $H^1_0(\D;\R^2)$
since its squared gradient has integral $2\pi E(w,w)$ and $w(1)=0$.
Its divergence equals $-u$. By Lemma~\ref{gaps} and integration by parts,
\[
 M(u,u)=E(w,w)\ge13M(w,w),\qquad
 M(u,u)=\int_0^1u'w r\dd r .
\]
Thus $\int_0^1(u')^2r\dd r\ge13M(u,u)$. The divergence identity
still holds after extension by zero. Taking Fourier transforms, we get
\[
 |\widehat u(\xi)|\le|\xi|\left|\int_{\D}e^{-ix\cdot\xi}
           w(|x|)\frac{x}{|x|}\dd x\right|.
\]
By \eqref{fourier}, Cauchy--Schwarz and Parseval's identity,
\[
 \int_{\D}u\,\K u\dd x\le 2\pi\sqrt{M(u,u)M(w,w)}
                   \le\frac{2\pi}{\sqrt{13}}M(u,u).
\]
The radial quotient is at least $\sqrt{13}(13+B)$, which exceeds
the upper bound in \eqref{upper}.

For the angular mode $m\ge1$, we may assume by symmetry that $0<r<s$.
The corresponding kernel is
\[
 \frac1s\sum_{j=0}^\infty
   \binom{2j}{j}\binom{2j+2m}{j+m}\left(\frac r{4s}\right)^{2j+m}.
\]
We multiply the binomial series for $(1-(r/s)e^{i\theta})^{-1/2}$ and $(1-(r/s)e^{-i\theta})^{-1/2}$,
take the coefficient of $e^{im\theta}$ and divide by $s$. Increasing $m$
by one multiplies each positive term by $\frac rs\frac{2j+2m+1}{2j+2m+2}<1$.
Thus replacing the radial part by its absolute value and $m\ge2$ by $1$
increases the denominator and lowers the angular energy. In the
first mode a minimizer has a radial part of one sign, since otherwise
taking its absolute value would lower the quotient. Two independent
minimizing radial parts would have a nonzero linear combination with
zero integral against $r\dd r$. It would also minimize the quotient,
a contradiction. Hence the radial part is simple, and $\cos\theta$ and $\sin\theta$
give the full eigenspace.

\subsection{The radial equation and the Bond number}
We choose the sign so that $v\ge0$. By \eqref{lift}, taking the
first variation of the quotient in a radial direction $z$ gives
\[
 v(1)z(1)+\langle v',z'\rangle+B\langle v,z\rangle=\lambda(B)\langle Pv,z\rangle .
\]
Integration by parts gives
\begin{equation}\label{robin}
 -(r^3v')'+Br^3v=\lambda(B)r^2\int_0^1 K(r,s)v(s)s^2\dd s
 \quad(0<r<1),\qquad v'(1)+v(1)=0.
\end{equation}
We first study the regularity at the center. By Cauchy--Schwarz,
\[
 |v(r)|\le |v(1)|+\|v'\|
             \left(\int_r^1 s^{-3}\dd s\right)^{1/2}=O(r^{-1}).
\]
Thus $v\in L^3(\mathbb B^4)$. The same holds for $Pv$ by Young's
inequality, since $|X|^{-3}$ is integrable on $|X|<2$. Integrating
\eqref{robin} and applying H\"older's inequality, we obtain
\[
 r^3v'(r)=B\int_0^r v(s)s^3\dd s
 -\lambda(B)\int_0^r\!\int_0^1 K(s,t)v(t)s^2t^2\dd t\dd s=O(r^{8/3}).
\]
A nonzero integration constant would give infinite energy.
Thus $v'(r)=O(r^{-1/3})$ and $v$ extends continuously to zero.
If $X,X'$ lie in the closed ball, $0<\delta=|X-X'|<1/2$ and $|z(Y)|\le1$ on $\mathbb B^4$, then
\[
 \frac1{4\pi^2}\left|\int_{\mathbb B^4}z(Y)
 \left(\frac1{|X-Y|^3}-\frac1{|X'-Y|^3}\right)\dd Y\right|
 \le\frac{5\delta}{2}+24\delta\log\frac1\delta.
\]
Indeed, on $|X-Y|<2\delta$ we have $|X'-Y|<3\delta$, so the two
kernels in \eqref{potential} have integrals at most $\delta$ and
$3\delta/2$, respectively. Elsewhere the mean value theorem bounds
the difference of the inverse cubes by $48\delta |X-Y|^{-4}$.
Integrating in polar coordinates gives the estimate.
It follows that $Pv$ is continuous. Dividing the formula for $r^3v'(r)$ by
$r^4$ and using the value of the potential at the origin, we find
\[
 \lim_{r\downarrow0}\frac{v'(r)}r
 =\frac14\left(Bv(0)-\frac{\lambda(B)}2\int_0^1 v(s)\dd s\right).
\]
By \eqref{robin}, $v''(r)$ has the same limit. Hence $v\in C^2[0,1]$,
$v'(0)=0$ and $\Delta v(0)=4v''(0)$.

Since the potential of $v$ is positive, \eqref{robin} gives
$\Delta v<0$ at any zero of $v$.
At such a minimum we have $v'=0$ and $v''\ge0$, even at the
endpoints by the boundary conditions. This is impossible. Thus
$v>0$ on $[0,1]$. We normalize $v(1)=1$. Then $v'(1)=-1$, $h_B'(1)=0$ and $h_B'(0)=v(0)>0$.

\begin{lemma}\label{monotone}
The functions $\lambda(B)$ and $v$ depend real analytically on $B$
near each $B\ge0$, with $v$ taking values in $C^2[0,1]$.
\end{lemma}
\begin{proof}
Fix $B_0\ge0$ and let $v_0$ be the normalized solution at $B_0$.
We first solve the equation with a prescribed value at the rim.
Let $p$ be the positive solution of $(-\Delta+B_0)p=0$ with
$p'(0)=0$, $p(1)=1$. Its power series is given in
\eqref{regular} with $t=\sqrt{B_0}$. For continuous $z$ let $Tz$ be the function
\[
 r\longmapsto p(r)\int_r^1
 \frac{\int_0^s t^3p(t)z(t)\dd t}{s^3p(s)^2}\dd s .
\]
It vanishes at $1$, and its derivative vanishes at $0$.
Differentiation gives $(-\Delta+B_0)Tz=z$.
Conversely, dividing the unknown by $p$ and integrating twice gives
this formula. Thus $T$ preserves nonnegativity and maps $C[0,1]$
boundedly into $C^2[0,1]$.

For $(B,y)$ near $(B_0,\lambda(B_0))$ we solve
$w=p+T(yPw+(B_0-B)w)$. If $|z|\le v_0$, then
$|\lambda(B_0)TPz|\le\lambda(B_0)TPv_0=v_0-p$. Hence in the weighted norm
$\max_{0\le r\le1}(|z(r)|/v_0(r))$ the operator $\lambda(B_0)TP$ has
norm at most $\max_{0\le r\le1}(1-p(r)/v_0(r))<1$. The same strict bound by one holds for the operator
$z\mapsto T(yPz+(B_0-B)z)$ by continuity. The geometric series gives a unique
solution analytic in $B,y$ with values in $C[0,1]$. Applying $T$ in
the equation gives analyticity in $C^2[0,1]$.

It remains to impose $1+w'(1)=0$. Multiplying the differential
equation by $w$ and integrating, we find
\[
 1+w'(1)=1+\|w'\|^2+B\|w\|^2-y\langle w,Pw\rangle.
\]
The derivative of the right-hand side in $y$ is $-\langle w,Pw\rangle<0$.
The terms involving $\partial_y w$ cancel by the equation and $\partial_y w(1)=0$.
The implicit function theorem gives $y=y(B)$. Since $w$ stays
positive near $v_0$, we compare it with the positive minimizer $v$.
Testing each equation against the other solution and subtracting
gives $(y-\lambda(B))\langle w,Pv\rangle=0$. Thus $y=\lambda(B)$ and $w=v$ by simplicity.
\end{proof}

\begin{lemma}\label{bounds}
For every radial $v\in L^2(\mathbb B^4)$ we have
$0\le\langle v,Pv\rangle\le 3\|v\|^2/8$. In particular,
\begin{equation}\label{lambda-bounds}
 \frac83\left(B+\frac{10}{3}\right)\le\lambda(B)
                      <\frac{29}{3}+\frac{17}{6}B .
\end{equation}
\end{lemma}
\begin{proof}
Positivity follows from \eqref{lift} and \eqref{fourier}. For the
upper bound we choose
$W(r)=1+3(1-r^2)/2+3(1-r^2)^2/4$. In \eqref{chord} the first
two terms then have equal coefficients. For $0\le y\le1$,
\[
 \frac{y+y^3}{2}=y^2+\frac{y(1-y)^2}2
               \le y^2+\frac{(1-y^2)^2}{8}.
\]
Apply this inequality and $y^5\le y^4$ with $y=\sqrt{1-r^2(1-u^2)}$.
Using $\frac4\pi\int_0^1(1-u^2)^{3/2}\dd u=3/4$ and
$\frac4\pi\int_0^1(1-u^2)^{5/2}\dd u=5/8$ gives
\[
 \frac1r\int_0^1 K(r,s)W(s)s^2\dd s
 \le\frac65-\frac{21r^2}{20}+\frac{13r^4}{64}
 =\frac38 W(r)-\frac5{64}\left(r^2-\frac{12}{25}\right)^2-\frac3{4000}
\]
for $0<r\le1$. We multiply
\[
 2|v(r)v(s)|\le v(r)^2\frac{W(s)}{W(r)}+v(s)^2\frac{W(r)}{W(s)}
\]
by $K(r,s)r^2s^2$ and integrate over $(0,1)^2$. By symmetry,
\[
 \langle v,Pv\rangle
 \le\int_0^1\!\int_0^1 K(r,s)\frac{v(r)^2W(s)}{W(r)}r^2s^2\dd s\dd r
 \le\frac38\|v\|^2 .
\]
The bounds on the eigenvalue follow from Lemma~\ref{gaps} and \eqref{upper}.
\end{proof}
\section{The radial profile of the fundamental mode}\label{sec:representation}

We show how the sign of $h_B''(1)$ determines all the critical points of $h_B$.
We write $v$ as a superposition of radial solutions whose coefficients
depend on the exterior potential and the two traces at the rim.

Fix $B\ge0$ and write $h_B=rv$, where $v(1)=1$ and $v'(1)=-1$.
In the whole space the Fourier multipliers of $-\Delta+B$ and $\lambda(B) P$
are $s^2+B$ and $\lambda(B)/s$. They agree at the unique positive
root $\mu$ of $\mu^3+B\mu=\lambda(B)$. Since $\lambda(B)<27+3B$ by
\eqref{upper}, we have $\mu<3<\pi$.
This bound determines the sign and concavity of the oscillatory term.

\subsection{An integral identity}
In this subsection we extend $v$ by zero outside $\mathbb B^4$
and define $Pv$ on all of $\R^4$ by \eqref{potential}. We claim that
$\widehat{Pv}(\xi)=\widehat v(\xi)/|\xi|$. Indeed, for $s>0$ we have
$1/s=\pi^{-1/2}\int_0^\infty a^{-1/2}e^{-as^2}\dd a$.
Taking the inverse Fourier transform with $s=|\xi|$ gives the kernel
\[
 \frac1{\sqrt\pi}\int_0^\infty
 a^{-1/2}\frac{e^{-|X|^2/(4a)}}{(4\pi a)^2}\dd a
 =\frac1{4\pi^2|X|^3}.
\]
We first integrate over a compact subinterval of $(0,\infty)$.
After convolution with the zero extension of $v$ we let the endpoints tend to zero and
infinity, respectively. In physical space the
convolution is dominated by $Pv$, which is bounded and decays as
$O(|X|^{-3})$ at infinity. In Fourier space the bound is $|\widehat v(\xi)|/|\xi|$,
which is square integrable since $\widehat v$ is bounded near zero
and belongs to $L^2(\R^4)$. Thus both limits hold in $L^2(\R^4)$.

We take all test functions to be real. For a smooth radial function
$w$ that decays rapidly at infinity together with all its derivatives, put
\begin{equation}\label{defect}
\begin{aligned}
 D(w)&=\int_0^1 v(r)(-\Delta+B)w(r)r^3\dd r
   -\lambda(B)\int_0^\infty\!\int_0^1 K(r,s)w(r)v(s)r^2s^2\dd s\dd r\\
 &=-w(1)-w'(1)-\lambda(B)\int_1^\infty\!\int_0^1
       K(r,s)w(r)v(s)r^2s^2\dd s\dd r .
\end{aligned}
\end{equation}
Integrating by parts twice and using \eqref{robin}, $v(1)=1$ and $v'(1)=-1$,
we obtain the second equality. Thus $D(w)$ depends only on the
values of $w$ on and outside the sphere.

\begin{lemma}\label{resolvent}
Let $\eta$ be a smooth radial function supported in a compact subset
of $\mathbb B^4$. For $t>0$ let $w_t$ be given by
$\widehat w_t(\xi)=\widehat\eta(\xi)/(|\xi|^2+t^2)$. Then
$(-\Delta+t^2)w_t=\eta$ on $\R^4$. Define
\[
 \varpi(t)=\frac{2\mu t^2}{\pi((B+\mu^2-t^2)^2+\mu^2t^2)}.
\]
We have
\begin{equation}\label{factorization}
 \langle (-\Delta-\mu^2)v,\eta\rangle
 =-(B+\mu^2)\int_0^\infty\varpi(t)D(w_t)\dd t .
\end{equation}
\end{lemma}
\begin{proof}
For $s>0$ we factor $s^3+Bs-\lambda(B)$ to obtain
\begin{equation}\label{symbol}
 s^2-\mu^2=
 \left(1-\frac{B+\mu^2}{s^2+\mu s+\mu^2+B}\right)
                    \left(s^2+B-\frac{\lambda(B)}s\right).
\end{equation}
We use the real integral identity
\begin{equation}\label{stieltjes}
 \frac1{s^2+\mu s+\mu^2+B}=\int_0^\infty\frac{\varpi(t)}{s^2+t^2}\dd t .
\end{equation}
The substitution $t\mapsto(B+\mu^2)/t$ gives the first equality below.
Averaging the two integrals and integrating explicitly gives the second.
\[
 \int_0^\infty\varpi(t)\dd t
 =\int_0^\infty\frac{B+\mu^2}{t^2}\varpi(t)\dd t
 =\frac1\pi\left[\arctan\frac{t^2-B-\mu^2}{\mu t}\right]_{0^+}^\infty=1 .
\]
We also have
\[
 \frac{[(s^2+B+\mu^2)^2-\mu^2s^2]\varpi(t)}{s^2+t^2}
 =\left(s^2+\frac{(B+\mu^2)^2}{t^2}\right)\varpi(t)
       -\frac{2\mu}{\pi}\frac{s^2}{s^2+t^2}.
\]
Integrating over $0<t<\infty$ and cancelling the positive factor
$s^2-\mu s+\mu^2+B$ proves \eqref{stieltjes}.

By Parseval's formula, \eqref{defect} takes the form
\[
 D(w)=\frac1{32\pi^6}
 \int_{\R^4}\left(|\xi|^2+B-\frac{\lambda(B)}{|\xi|}\right)
       \widehat v(\xi)\overline{\widehat w(\xi)}\dd\xi .
\]
Here we divided by $2\pi^2$ to pass to radial integrals. We multiply
\eqref{symbol}, with $s=|\xi|$, by $\widehat v\,\overline{\widehat\eta}$ and integrate with
the same normalization. On the left we may integrate by parts since
$\eta$ vanishes near the rim. On the right the first term is $D(\eta)=0$.
By \eqref{stieltjes} the other term is the integral in
\eqref{factorization}. Absolute convergence justifies the interchange
of integrals. In fact, $\widehat v$ is bounded, $\widehat\eta$ decays rapidly and
\eqref{stieltjes} bounds the singularity at zero by a multiple of $1/|\xi|$.
\end{proof}

\subsection{The interior and exterior radial solutions}
For $t>0$ consider $(s^3w')'=t^2s^3w$ with $w(1)=1$.
Let $p_t$ be the solution on $[0,1]$ regular at zero and $u_t$ the
solution on $[1,\infty)$ decaying at infinity. We have
\begin{equation}\label{regular}
 p_t(r)=\frac{\displaystyle\sum_{k=0}^\infty
            \frac{(tr)^{2k}}{4^k k!(k+1)!}}
           {\displaystyle\sum_{k=0}^\infty
            \frac{t^{2k}}{4^k k!(k+1)!}},\qquad
 u_t(s)=\frac{\displaystyle\int_t^\infty e^{-sy}\sqrt{y^2-t^2}\dd y}
               {\displaystyle\int_t^\infty e^{-y}\sqrt{y^2-t^2}\dd y}.
\end{equation}
We verify the series by substitution. For the exterior solution
we integrate by parts using $( (y^2-t^2)^{3/2})'=3y\sqrt{y^2-t^2}$. At $t=0$ the two formulas give $1$ and $s^{-2}$, respectively.
Also, $p_t'(1)>0$ for $t>0$.

Let $t_2>t_1\ge0$. Multiplying each equation by the other solution
and subtracting, we find
\[
 \big[s^3(u_{t_1}u_{t_2}'-u_{t_2}u_{t_1}')\big]'
       =(t_2^2-t_1^2)s^3u_{t_1}u_{t_2}>0 .
\]
By \eqref{regular} the increasing expression in brackets tends to zero
at infinity. Thus it is negative for $s\ge1$. Dividing by $s^3u_{t_1}^2$ gives $(u_{t_2}/u_{t_1})'<0$.
Both solutions equal one at $s=1$, so
\begin{equation}\label{exterior-comparison}
 u_{t_2}(s)<u_{t_1}(s)\quad(s>1),\qquad
 u_{t_2}'(1)<u_{t_1}'(1).
\end{equation}
The estimate $u_t'(1)\le-t$ also follows directly from \eqref{regular}.

\begin{samepage}
\begin{lemma}\label{onechange}
For $t>0$ define
\begin{equation}\label{balance}
 a(t)=\frac{(B+\mu^2)\varpi(t)}{p_t'(1)-u_t'(1)}
 \left[1+u_t'(1)+\lambda(B)\int_1^\infty\!\int_0^1
 K(s,r)u_t(s)v(r)s^2r^2\dd r\dd s\right].
\end{equation}
The function $a$ has a unique zero $\tau$ in $(0,\infty)$.
It is positive on $(0,\tau)$ and negative on $(\tau,\infty)$.
Moreover $a\in L^1(0,\infty)$ and
\begin{equation}\label{mixture}
          (-\Delta-\mu^2)v(r)=\int_0^\infty a(t)p_t(r)\dd t
                    \qquad(0\le r<1).
\end{equation}
\end{lemma}
\end{samepage}
\begin{proof}
We first evaluate $D(w_t)$ in Lemma~\ref{resolvent}. The Fourier
formula shows that $w_t$ and its derivatives decrease rapidly.
For $s\ge1$ we have $w_t(s)=w_t(1)u_t(s)$. The difference solves the
homogeneous equation and vanishes at $1$ and at infinity, so it has
neither a positive maximum nor a negative minimum. On $[0,1]$ we
multiply $(-\Delta+t^2)w_t=\eta$ by $p_t$ and subtract the equation for $p_t$
multiplied by $w_t$. By \eqref{radial-lap},
\[
 \begin{aligned}
 \langle p_t,\eta\rangle
 &=\int_0^1 p_t(r)\eta(r)\,r^3\dd r
   =\big[r^3(p_t'w_t-p_tw_t')\big]_0^1\\
 &=p_t'(1)w_t(1)-w_t'(1)
   =\big(p_t'(1)-u_t'(1)\big)w_t(1).
 \end{aligned}
\]
Substituting $w_t(s)=w_t(1)u_t(s)$ for $s\ge1$ into \eqref{defect}
and using \eqref{factorization}, we obtain
\[
 \langle (-\Delta-\mu^2)v,\eta\rangle
     =\int_0^\infty a(t)\langle p_t,\eta\rangle\dd t .
\]

By \eqref{exterior-comparison}, $u_t(s)\le s^{-2}$ and
$-u_t'(1)\ge2$. The integral in \eqref{balance} is bounded uniformly in $t$.
Indeed, $\int_0^1 K(s,r)v(r)r^2\dd r$ is continuous for $s\ge1$
and is $O(s^{-2})$ at infinity by \eqref{potential} and \eqref{lift}.
The denominator of $a(t)$ is at least
$|u_t'(1)|\ge2$. Thus $|a(t)|/\varpi(t)$ is bounded for fixed $B$, so $a$ is
integrable. Since $0<p_t\le1$, the right-hand side of \eqref{mixture}
is continuous. The two sides agree when tested against any such $\eta$.
Thus \eqref{mixture} holds pointwise.

By \eqref{regular} and dominated convergence the expression in
brackets in \eqref{balance} is continuous up to $t=0$. Both $u_t'(1)$
and the integral decrease strictly by \eqref{exterior-comparison}.
Since $u_t'(1)\le-t$, the expression tends to $-\infty$ as $t\to\infty$.

To determine the sign at zero, recall from \eqref{chord} with $j=0$
that $\int_0^1 K(r,s)s^2\dd s<r/2$ for $0<r\le1$.
Integrating \eqref{robin} and using symmetry, we obtain
\[
 1+B\int_0^1 v(r)r^3\dd r
   =\lambda(B)\int_0^1\!\int_0^1 K(r,s)v(r)r^2s^2\dd s\dd r
   <\frac{\lambda(B)}2\int_0^1 v(r)r^3\dd r .
\]
At $t=0$ we have $u_0(s)=s^{-2}$. For $0\le r\le1<s$, the first
term of the series in Section~\ref{sec:lift} gives $K(s,r)\ge r/(2s^2)$.
Thus the bracket in \eqref{balance} at $t=0$ satisfies
\[
 -1+\lambda(B)\int_1^\infty\!\int_0^1 K(s,r)v(r)r^2\dd r\dd s
 \ge -1+\frac{\lambda(B)}2\int_0^1 v(r)r^3\dd r>0 .
\]
The factor outside the brackets is positive for $t>0$, so $a$ has the asserted signs.
\end{proof}

\subsection{The zeros of the radial curvature}\label{sec:shape}

Since $h_B(r)=rv(r)$, equation \eqref{robin} gives
\[
 h_B''(r)=-v'(r)+Bh_B(r)-\lambda(B)\int_0^1 K(r,s)v(s)s^2\dd s .
\]
Using $v'(1)=-1$ and $h_B(1)=1$, we obtain
\begin{equation}\label{curvature}
 C(B)=h_B''(1)=1+B-\lambda(B)\int_0^1 K(1,s)v(s)s^2\dd s .
\end{equation}

\begin{samepage}
\begin{proposition}\label{unimodal}
If $h_B''(s)=0$ for some $0<s\le1$, then
\begin{equation}\label{divided}
             r\longmapsto \frac{h_B''(r)}{r-s}
\end{equation}
is positive and strictly increasing on $(0,1)$, with the value
$h_B'''(s)$ at an interior zero. Consequently, if $C(B)\le0$, then
$h_B''<0$ and $h_B'>0$ on $(0,1)$. If $C(B)>0$, then $h_B'$ and $h_B''$
have exactly one zero each in $(0,1)$, in that order.
In both cases $v=h_B/r$ is strictly decreasing.
\end{proposition}
\end{samepage}

\noindent\textit{The oscillatory term.}
Let $j_\mu$ solve $(-\Delta-\mu^2)j_\mu=0$ with $j_\mu(0)=1$
and $j_\mu'(0)=0$. The average of $\cos(\mu X\cdot Y)$ over
$|Y|=1$ in $\R^4$ equals $j_\mu(|X|)$ by the equation and normalization.
Integration by parts in the angle gives
\[
 rj_\mu(r)=\frac2{\pi\mu}\int_0^\pi
                      \sin(\mu r\cos\theta)\cos\theta\dd\theta .
\]
Since $\mu<\pi$, the integrand is positive for $0<r\le1$ except at
$\theta=\pi/2$. Thus $j_\mu>0$. Differentiating twice and then twice more gives
\begin{equation}\label{sinc}
 J(r):=-(rj_\mu(r))''>0,\qquad J''(r)<0\quad(0<r\le1),
 \qquad J(0)=0 .
\end{equation}

The solution of \eqref{mixture} in the ball has the following form
for some real constant $c$.
\begin{equation}\label{expansion}
 v(r)=c\,j_\mu(r)-\int_0^\infty
                    \frac{a(t)}{t^2+\mu^2}p_t(r)\dd t .
\end{equation}
By \eqref{regular}, $p_t$ is positive and increasing.
Integrating $(r^3p_t')'=t^2r^3p_t$, we obtain
\begin{equation}\label{dominate}
 0\le\frac{p_t'(r)}r\le\frac{t^2p_t(r)}4,\qquad
 0<p_t''(r)\le t^2,\qquad
 0<\frac{(rp_t(r))''}r=t^2p_t(r)-\frac{p_t'(r)}r\le t^2
\end{equation}
for $t>0$, also at $r=0$ by continuity. Since $a\in L^1(0,\infty)$,
we may differentiate twice up to the rim. The identity
$(-\Delta-\mu^2)p_t=-(t^2+\mu^2)p_t$ shows that the negative of the
integral solves \eqref{mixture}. For any regular radial solution $w$
of the homogeneous equation, $r^3(j_\mu w'-j_\mu'w)$ is constant
and vanishes at zero. Thus $w/j_\mu$ is constant, proving \eqref{expansion}.

Recall that $a$ changes sign at $\tau$. Green's identity with $p_\tau$ gives
\[
\begin{aligned}
 1+p_\tau'(1)
   &= \langle (-\Delta+\tau^2)v,p_\tau\rangle\\
   &=c(\mu^2+\tau^2)\langle j_\mu,p_\tau\rangle
     +\int_0^\infty\frac{t^2-\tau^2}{t^2+\mu^2}
                      a(t)\langle p_t,p_\tau\rangle\dd t .
\end{aligned}
\]
By Lemma~\ref{onechange} the integral is nonpositive. Since $j_\mu,p_\tau>0$, we have $c>0$.

\noindent\textit{The signs of the coefficients.}
Expanding only the integral in \eqref{expansion}, we obtain
\begin{equation}\label{power}
\begin{aligned}
 h_B''(r)&=-cJ(r)+\sum_{n=0}^\infty b_n r^{2n+1},\\
 b_n&=-\frac{2n+3}{2\cdot4^n n!(n+2)!}
     \int_0^\infty\frac{a(t)t^{2n+2}p_t(0)}{t^2+\mu^2}\dd t .
\end{aligned}
\end{equation}
The series is absolutely convergent up to the rim. In fact
\[
 \sum_{n=0}^\infty |b_n|
 \le\int_0^\infty\frac{|a(t)|}{t^2+\mu^2}
       \left.(rp_t(r))''\right|_{r=1}\dd t
 \le\int_0^\infty |a(t)|\dd t
\]
by \eqref{regular} and \eqref{dominate}. By Lemma~\ref{onechange},
$(t^2-\tau^2)a(t)<0$ for $t>0$, $t\ne\tau$. Hence
\[
 \int_0^\infty\frac{a(t)t^{2n+4}p_t(0)}{t^2+\mu^2}\dd t
 <\tau^2\int_0^\infty\frac{a(t)t^{2n+2}p_t(0)}{t^2+\mu^2}\dd t .
\]
The minus sign in \eqref{power} shows that $b_n>0$ implies
$b_{n+1}>0$.

\begin{proof}[Proof of Proposition~\ref{unimodal}]
Suppose $h_B''(s)=0$ with $0<s\le1$. By \eqref{power},
$\sum_{n=0}^\infty b_n s^{2n+1}=cJ(s)>0$. Let $m$ be the least odd
exponent with a positive coefficient. Then $(2n+1-m)b_n\ge0$
for every $n\ge0$. Subtracting $r^m h_B''(s)=0$ from $s^m h_B''(r)$ and
dividing by $r-s$, we obtain
\begin{equation}\label{shape-identity}
\begin{aligned}
 s^m\frac{h_B''(r)}{r-s}
 &=c\left[J(s)\frac{r^m-s^m}{r-s}
          -s^m\frac{J(r)-J(s)}{r-s}\right]\\
 &\quad+\sum_{n=0}^\infty b_n\frac{s^m r^{2n+1}-r^m s^{2n+1}}{r-s}.
\end{aligned}
\end{equation}
The bracket vanishes at $r=0$ and increases strictly with $r$.
Indeed, $(r^m-s^m)/(r-s)$ is nondecreasing, whereas the secant
slope of $J$ at $s$ decreases strictly by \eqref{sinc}.
Each summand is a polynomial in $r$ with nonnegative coefficients
and zero constant term. For $2n+1<m$ the minus sign in the
geometric sum cancels the sign of $b_n$.

For $r\ne s$ the series converges absolutely by \eqref{power}, even
when $s=1$. If $s<1$, we may differentiate \eqref{power} term by
term near $s$. At $r=s$ the left side of \eqref{shape-identity} is
$s^m h_B'''(s)$ and the bracket is strictly positive. Thus $h_B'''(s)>0$,
which proves \eqref{divided}.
An interior zero implies $h_B''<0$ to its left and $h_B''>0$ to its right.
The positive increasing quotient gives $C(B)>0$ on passage to the rim.

Now $\int_0^1 h_B''(r)\dd r=-v(0)<0$. If $C(B)\le0$ there is no
interior zero, so $h_B''<0$ throughout $(0,1)$. This includes
$C(B)=0$. Integrating back from $h_B'(1)=0$ gives $h_B'>0$.
If $C(B)>0$, the integral forces an interior zero $s_B$ of $h_B''$.
Then $h_B'$ strictly decreases up to $s_B$ and strictly increases
thereafter to zero. Since $h_B'(0)=v(0)>0$, there is exactly one
interior zero $r_B$ of $h_B'$ and $r_B<s_B$.

Finally, $r^2v'=rh_B'-h_B=\int_0^r y h_B''(y)\dd y<0$ on the initial
concave part, and $rh_B'-h_B<0$ whenever $h_B'\le0$ and $r>0$.
\end{proof}

\subsection{A sharp comparison for the slope}
Suppose $C(B)>0$. Since $\int_{r_B}^1 h_B''(r)\dd r=0$, we have
\begin{equation}\label{midpoint}
 s_B=\frac{\displaystyle\int_{r_B}^1 r\,\frac{h_B''(r)}{r-s_B}\dd r}
          {\displaystyle\int_{r_B}^1 \frac{h_B''(r)}{r-s_B}\dd r}
       >\frac{1+r_B}{2}.
\end{equation}
The weight $h_B''(r)/(r-s_B)$ is positive and strictly increasing by
Proposition~\ref{unimodal}. Pairing points equidistant from the
midpoint, we see that the weighted mean lies strictly to its right.
We claim that
\begin{equation}\label{slope-quotient}
    r\longmapsto \frac{h_B'(r)}{(r_B-r)(1-r)}
\end{equation}
is positive and strictly increasing on $[0,1]$. We use the continuous
values $-h_B''(r_B)/(1-r_B)$ at $r_B$ and $C(B)/(1-r_B)$ at $1$.

We compare the derivatives of the numerator and denominator
in \eqref{slope-quotient}. For $0\le r<(1+r_B)/2$ or $s_B\le r\le1$,
their ratio is
\[
 \frac{h_B''(r)}{2r-1-r_B}
   =\frac{h_B''(r)}{r-s_B}\,\frac{r-s_B}{2r-1-r_B}.
\]
Both factors are nonnegative and strictly increasing on each
interval by Proposition~\ref{unimodal} and \eqref{midpoint}.
On the first interval both numerator and denominator in
\eqref{slope-quotient} vanish at $r_B$. Their ratio is thus the
average of the displayed function between $r$ and $r_B$ with
weight $|2t-1-r_B|\dd t$. On the second interval we take the corresponding
average between $r$ and $1$. Both averages increase strictly with $r$.
For $(1+r_B)/2\le r\le s_B$ the ratio is
$(-h_B'(r))/[(r-r_B)(1-r)]$. The positive numerator increases
strictly and the positive denominator decreases strictly.
Continuity proves the claim.

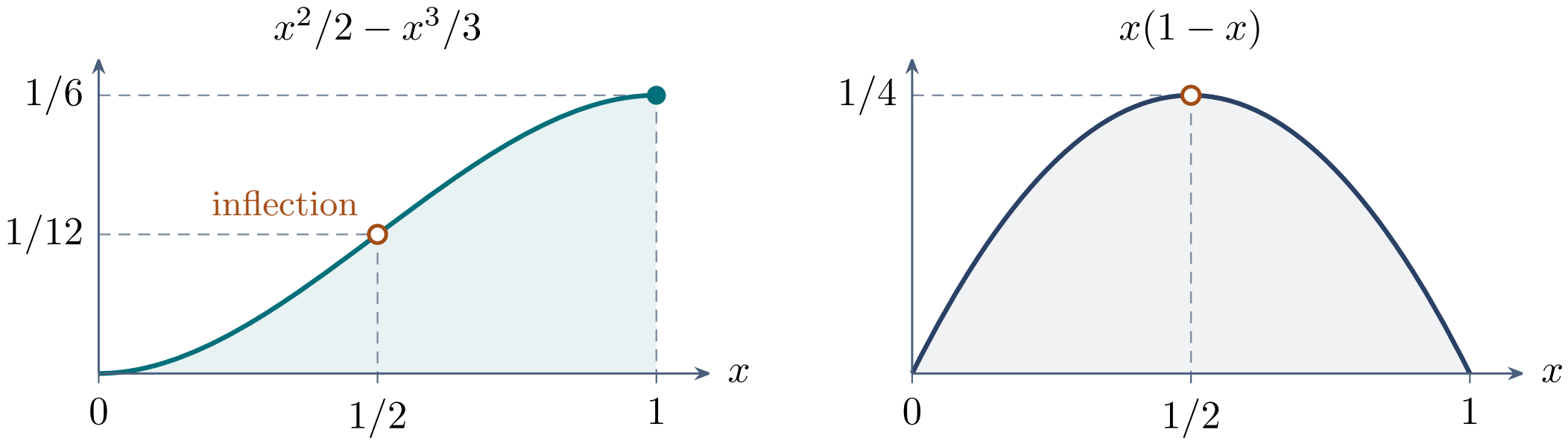
\begin{figure}[tbp]
\centering
\begingroup
\small\setlength{\unitlength}{1bp}%
\begin{picture}(399.645,115.674)
\put(0,0){\WavePaths{%
0.91 0.9492 0.9527 rg
27.397 19.885 m 74.1685 19.885 120.94 89.9017 167.7137 89.9017 c 167.7137 19.885 l
27.397 19.885 l f
0.4988 0.5529 0.6377 RG 0.4483 w
[ 2.98883 1.99255 ] 0 d
27.397 89.9017 m 167.7137 89.9017 l 167.7137 19.885 l 27.397 54.8933 m 97.5553 54.8933 l
97.5553 19.885 l S
0 0.4353 0.4745 RG 1.1955 w
[] 0 d
27.397 19.885 m 74.1685 19.885 120.94 89.9017 167.7137 89.9017 c S
0 0.4353 0.4745 rg
170.1047 89.9017 m 170.1047 91.2222 169.0342 92.2927 167.7137 92.2927 c 166.3931 92.2927
165.3226 91.2222 165.3226 89.9017 c 165.3226 88.5811 166.3931 87.5106 167.7137 87.5106 c
169.0342 87.5106 170.1047 88.5811 170.1047 89.9017 c f
1 1 1 rg
99.7471 54.8933 m 99.7471 56.1038 98.7658 57.0851 97.5553 57.0851 c 96.3448 57.0851
95.3635 56.1038 95.3635 54.8933 c 95.3635 53.6828 96.3448 52.7015 97.5553 52.7015 c
98.7658 52.7015 99.7471 53.6828 99.7471 54.8933 c f
0.6392 0.298 0.0863 RG 0.9465 w
99.7471 54.8933 m 99.7471 56.1038 98.7658 57.0851 97.5553 57.0851 c 96.3448 57.0851
95.3635 56.1038 95.3635 54.8933 c 95.3635 53.6828 96.3448 52.7015 97.5553 52.7015 c
98.7658 52.7015 99.7471 53.6828 99.7471 54.8933 c S
}}%
\put(0,0){\WavePaths{%
0.9415 0.9478 0.9577 rg
232.0611 19.885 m 278.8326 113.2402 325.6041 113.2402 372.3778 19.885 c 232.0611 19.885
l f
0.4988 0.5529 0.6377 RG 0.4483 w
[ 2.98883 1.99255 ] 0 d
232.0611 89.9017 m 302.2194 89.9017 l 302.2194 19.885 l S
0.1647 0.2549 0.3961 RG 1.1955 w
[] 0 d
232.0611 19.885 m 278.8326 113.2402 325.6041 113.2402 372.3778 19.885 c S
1 1 1 rg
304.4112 89.9017 m 304.4112 91.1122 303.4299 92.0935 302.2194 92.0935 c 301.0089 92.0935
300.0276 91.1122 300.0276 89.9017 c 300.0276 88.6912 301.0089 87.7099 302.2194 87.7099 c
303.4299 87.7099 304.4112 88.6912 304.4112 89.9017 c f
0.6392 0.298 0.0863 RG 0.9465 w
304.4112 89.9017 m 304.4112 91.1122 303.4299 92.0935 302.2194 92.0935 c 301.0089 92.0935
300.0276 91.1122 300.0276 89.9017 c 300.0276 88.6912 301.0089 87.7099 302.2194 87.7099 c
303.4299 87.7099 304.4112 88.6912 304.4112 89.9017 c S
}}%
\put(0,0){\WavePaths{%
0.29 0.3667 0.4867 RG 0.5479 w
[] 0 d
27.397 19.885 m 178.9103 19.885 l S
0.29 0.3667 0.4867 rg
180.9659 19.885 m 178.0954 20.9704 l 179.0472 19.885 l 178.0954 18.7996 l 180.9659
19.885 l f
0.29 0.3667 0.4867 RG 0.5479 w
180.9659 19.885 m 178.0954 20.9704 l 179.0472 19.885 l 178.0954 18.7996 l 180.9659
19.885 l S
0.29 0.3667 0.4867 RG 0.5479 w
27.397 19.885 m 27.397 96.868 l S
0.29 0.3667 0.4867 rg
27.397 98.9237 m 26.3116 96.0532 l 27.397 97.005 l 28.4824 96.0532 l 27.397 98.9237 l f
0.29 0.3667 0.4867 RG 0.5479 w
27.397 98.9237 m 26.3116 96.0532 l 27.397 97.005 l 28.4824 96.0532 l 27.397 98.9237 l S
0.29 0.3667 0.4867 RG 0.3985 w
27.397 19.885 m 27.397 17.4342 l S
0.29 0.3667 0.4867 RG 0.3985 w
97.5553 19.885 m 97.5553 17.4342 l S
0.29 0.3667 0.4867 RG 0.3985 w
167.7137 19.885 m 167.7137 17.4342 l S
}}%
\put(0,0){\WavePaths{%
0.29 0.3667 0.4867 RG 0.5479 w
[] 0 d
232.0611 19.885 m 383.5743 19.885 l S
0.29 0.3667 0.4867 rg
385.63 19.885 m 382.7595 20.9704 l 383.7113 19.885 l 382.7595 18.7996 l 385.63 19.885 l f
0.29 0.3667 0.4867 RG 0.5479 w
385.63 19.885 m 382.7595 20.9704 l 383.7113 19.885 l 382.7595 18.7996 l 385.63 19.885 l S
0.29 0.3667 0.4867 RG 0.5479 w
232.0611 19.885 m 232.0611 96.868 l S
0.29 0.3667 0.4867 rg
232.0611 98.9237 m 230.9756 96.0532 l 232.0611 97.005 l 233.1465 96.0532 l 232.0611
98.9237 l f
0.29 0.3667 0.4867 RG 0.5479 w
232.0611 98.9237 m 230.9756 96.0532 l 232.0611 97.005 l 233.1465 96.0532 l 232.0611
98.9237 l S
0.29 0.3667 0.4867 RG 0.3985 w
232.0611 19.885 m 232.0611 17.4342 l S
0.29 0.3667 0.4867 RG 0.3985 w
302.2194 19.885 m 302.2194 17.4342 l S
0.29 0.3667 0.4867 RG 0.3985 w
372.3778 19.885 m 372.3778 17.4342 l S
}}%
\put(71.34,103.928){$x^2/2-x^3/3$}%
\put(8.617,87.41){$1/6$}%
\put(3.636,52.402){$1/12$}%
\put(55.858,59.724){\footnotesize\color{warm}inflection}%
\put(284.068,103.928){$x(1-x)$}%
\put(213.279,87.41){$1/4$}%
\put(185.654,17.74){$x$}%
\put(24.906,7.178){$0$}%
\put(90.082,6.127){$1/2$}%
\put(165.221,7.178){$1$}%
\put(390.315,17.74){$x$}%
\put(229.567,7.178){$0$}%
\put(294.743,6.127){$1/2$}%
\put(369.882,7.178){$1$}%
\end{picture}%
\endgroup
\caption{From the rim ($x=0$) to the crest ($x=1$).
The shaded regions bound the normalized height
$[h_B(1-d_Bx)-1]/[C(B)d_B^2]$ on the left and its derivative
$-h_B'(1-d_Bx)/[C(B)d_B]$ on the right for every $B>B_*$.
The curves give their limits as $B\downarrow B_*$. The open circles
mark the inflection point and the corresponding maximum slope.}
\label{fig:cubic}
\end{figure}

Recall that $d_B=1-r_B$. Substituting $r=1-d_Bx$ into
\eqref{slope-quotient} and multiplying by $d_B/C(B)$, we find that
\begin{equation}\label{rescaled}
 x\longmapsto\frac{-h_B'(1-d_Bx)}{C(B)d_B\,x(1-x)}
\end{equation}
is strictly decreasing on $[0,1/d_B]$ after continuous extension at
$0$ and $1$. The value of \eqref{rescaled} at zero is one.
Since $h_B'<0$ on $(r_B,1)$, we obtain for $0<x<1$
\begin{equation}\label{global-cubic}
 0<\frac{-h_B'(1-d_Bx)}{C(B)d_B}<x(1-x),\qquad
 0<\frac{h_B(1-d_Bx)-1}{C(B)d_B^2}<\frac{x^2}{2}-\frac{x^3}{3}.
\end{equation}
The second inequality follows by integration from $0$ to $x$ and
remains strict at $x=1$. In Subsection~\ref{sec:edge} we prove that
both bounds are sharp (Figure~\ref{fig:cubic}).

\section{Proof of Theorem~\ref{main}}\label{sec:crossing}

\subsection{The sign of the curvature at the rim}

At $(1,0)$ the angular second derivative is $-1$. By
Proposition~\ref{unimodal}, the sign of $h_B''(1)$ determines the
location of the crest. An energy identity confines the zeros of the
rim curvature to an interval on which we prove strict monotonicity.

\begin{proposition}\label{cross}
For every $B\ge0$ we have
\begin{equation}\label{pohozaev}
 2C(B)=1+B-\int_0^1\left[3(h_B')^2+
      \left(\frac3{r^2}+B\right)h_B^2\right]r\dd r.
\end{equation}
Moreover, $C(B)<0$ on $[0,8/3]$, $C(B)>0$ for $B\ge7$, and
$C'(B)>1/60$ on $[0,7]$.
\end{proposition}

\begin{proof}
We first eliminate the nonlocal term by dilation.
For $0<a\le1$, we integrate $u\,\K u$ over the disk of radius $a$,
restricting both variables to that disk and keeping $u=h_B(r)\cos\theta$ fixed.
Dividing by $\pi$ and scaling to the unit disk, we obtain
\[
 \frac1{2\pi^2}\iint_{|x|,|y|<a}
       \frac{u(x)u(y)}{|x-y|}\dd x\dd y
  =a^3\int_0^1\!\int_0^1 K(r,s)h_B(ar)h_B(as)rs\dd s\dd r .
\]
We differentiate at $a=1$ from the left. Each boundary integral
equals the potential at $(1,0)$ since $h_B(1)=1$. To see that the potentials converge
uniformly as $a\uparrow1$, split the integral at distance $\sqrt{1-a}$
from the point of evaluation. The removed annulus has potential
$O(\sqrt{1-a})$ and hence self-interaction $O((1-a)^{3/2})$. We obtain
\[
 2\int_0^1 K(1,s)h_B(s)\,s\dd s=3M(h_B,Kh_B)+2M(rh_B',Kh_B).
\]
We test the eigenvalue equation with $rh_B'$. Integration by parts
and the boundary condition $h_B'(1)=0$ give $2E(h_B,rh_B')=1$ and $2M(h_B,rh_B')=1-2M(h_B,h_B)$.
Using \eqref{lift} and the identity \eqref{curvature} from Subsection~\ref{sec:shape}, we obtain
$2(1+B-C(B))=1+B+3E(h_B,h_B)+BM(h_B,h_B)$, proving \eqref{pohozaev}.

By \eqref{lift} and Proposition~\ref{unimodal}, $E(h_B,h_B)>1$ and
$M(h_B,h_B)>1/4$, so $2C(B)<3B/4-2$. To bound $B$ from above when
$C(B)\le0$, we use the angular kernel from Section~\ref{sec:lift}.
For $0<s<1$ we have
\[
 \frac{K(1,s)}s=\sum_{j=0}^\infty
 \frac{\binom{2j}{j}\binom{2j+2}{j+1}}{4^{2j+1}}s^{2j}.
\]
If $C(B)\le0$, Proposition~\ref{unimodal} gives $h_B\le1$, so
$v(s)\le1/s$. The first two coefficients in the sum are $1/2$ and
$3/16$. For $j\ge2$ we use $1/(2j+3)\le(8/7)/(2j+4)$ and sum
the remaining terms by \eqref{moments}. This gives
\begin{equation}\label{rim-upper}
 \int_0^1 K(1,s)v(s)s^2\dd s\le\frac16+\frac3{80}
    +\frac87\left(\frac2{3\pi}-\frac18-\frac1{32}\right)
 <\frac{27}{100}.
\end{equation}
By \eqref{curvature} and \eqref{upper},
$1+B<(27/100)(29/3+17B/6)$, which implies $B<7$.

To prove strict monotonicity on $[0,7]$, we first show that
$\|v\|^2\le1/2$ throughout this interval. This follows from
$h_B\le1$ if $C(B)\le0$. If $C(B)\ge0$, \eqref{pohozaev} and Lemma~\ref{gaps} give
\[
       \|v\|^2=M(h_B,h_B)\le\frac{1+B}{10+B}\le\frac8{17}.
\]
For every nonzero radial $w\in H^1(\mathbb B^4)$ with $w(1)=0$ we claim that
\begin{equation}\label{dual}
 \left|\int_0^1 K(1,s)w(s)s^2\dd s\right|
 \le\frac{2}{3\pi\sqrt6}\norm{w'}<\frac7{80}\norm{w'} .
\end{equation}
Indeed, the positive coefficients above show that $K(1,s)/s$ is increasing.
Thus $K(1,tr)\le tK(1,r)$ for $0<t\le1$ and $0<r<1$. By \eqref{moments},
\[
 \int_0^t K(1,s)s^2\dd s=t^3\int_0^1 K(1,tr)r^2\dd r
 \le t^4\int_0^1 K(1,r)r^2\dd r=\frac{2t^4}{3\pi}.
\]
Since $w(s)=-\int_s^1 w'(t)\dd t$, changing the order of integration gives
\[
 \int_0^1 K(1,s)|w(s)|s^2\dd s
 \le\frac{2}{3\pi}\int_0^1 |w'(t)|t^4\dd t
 \le\frac{2}{3\pi}\left(\int_0^1 t^5\dd t\right)^{1/2}\|w'\| .
\]
This proves \eqref{dual}. Subtracting $w(1)$ first and using \eqref{moments}
gives continuity of the integral on the whole energy space.

Differentiating the variational quotient with respect to $B$ at the minimizer gives
\begin{equation}\label{HF}
 \lambda'(B)=\frac{\norm v^2}{\langle v,Pv\rangle}
 \le\frac{\lambda(B)}{B+10/3}<\frac{29}{10}
\end{equation}
by Lemma~\ref{gaps} and \eqref{upper}. By \eqref{rim-upper} for $C(B)\le0$
and \eqref{curvature} for $C(B)>0$, we obtain
\[
 \lambda'(B)\int_0^1 K(1,s)v(s)s^2\dd s
 \le\max\left\{\frac{29}{10}\frac{27}{100},\frac{1+B}{B+10/3}\right\}
 <\frac{47}{60}.
\]
We differentiate \eqref{robin} in $B$. Since $v(1)=1$ for all $B$,
$\partial_B v$ vanishes at the rim and satisfies
\[
 -\frac{(r^3\partial_B v')'}{r^3}+B\partial_B v+v
 =\frac1r\int_0^1 K(r,s)
 \big[\lambda'(B)v(s)+\lambda(B)\partial_B v(s)\big]s^2\dd s .
\]
Moving all terms in $\partial_B v$ to the left leaves $\lambda'(B)Pv-v$
on the right. This function is orthogonal to $v$ by \eqref{HF}.
Cauchy--Schwarz for the positive form $\langle v,Pz\rangle$ and
Lemma~\ref{bounds} give
\[
 \|Pv\|^2=\sup_{\|z\|=1}|\langle Pv,z\rangle|^2
 \le\langle v,Pv\rangle\sup_{\|z\|=1}\langle z,Pz\rangle
 \le\tfrac38\langle v,Pv\rangle .
\]
Using \eqref{HF}, we obtain
\[
 \norm{\lambda'(B) Pv-v}^2
 =[\lambda'(B)]^2\norm{Pv}^2-\norm v^2
 \le(3\lambda'(B)/8-1)\norm v^2.
\]
By \eqref{upper}, $\lambda(B)<59/2$ and $3\lambda(B)/8-B<65/16$.
Consequently
\[
 \lambda(B)^2(3\lambda'(B)/8-1)
 \le\frac{\lambda(B)^2}{B+10/3}\left(\frac{3\lambda(B)}{8}-B-\frac{10}3\right)
 <\frac{29}{10}\frac{59}2\left(\frac{65}{16}-\frac{10}3\right)<64.
\]
We test the differentiated equation with $\partial_B v$. Since this function
vanishes at the rim, Lemma~\ref{gaps} gives
\[
 \lambda(B)\|\partial_B v'\|
 \le\frac{\sqrt{13}}{13-65/16}\lambda(B)\|\lambda'(B) Pv-v\|
 \le\frac{\sqrt{13}}{13-65/16}\frac8{\sqrt2}.
\]
Applying \eqref{dual} to $\partial_B v$ gives
\[
 \lambda(B)\left|\int_0^1 K(1,s)\partial_B v(s)s^2\dd s\right|
 \le\frac7{80}\frac{\sqrt{13}}{13-65/16}\frac8{\sqrt2}<\frac15 .
\]
We may differentiate \eqref{curvature} by Lemma~\ref{monotone} and \eqref{moments}.
Combining the two estimates, we conclude that
\[
 C'(B)=1-\int_0^1 K(1,s)
 \big[\lambda'(B)v(s)+\lambda(B)\partial_B v(s)\big]s^2\dd s
 >1-\frac{47}{60}-\frac15=\frac1{60}.\qedhere
\]
\end{proof}

\begin{proof}[Proof of the classification in Theorem~\ref{main}]
By Lemma~\ref{monotone}, \eqref{curvature} and \eqref{dual}, $C$
is real analytic. Proposition~\ref{cross} gives a unique zero
$B_*\in(8/3,7)$ and determines the sign of $C$ on either side.
The shape of the profile and the strict inequalities follow from
Proposition~\ref{unimodal}, \eqref{midpoint}, \eqref{slope-quotient}
and \eqref{global-cubic}.

After a rotation we have $u(x)=x_1v(|x|)$. Thus $\nabla u(0)=(v(0),0)\ne(0,0)$.
For $r>0$ the angular derivative vanishes only at $\theta=0,\pi$
modulo $2\pi$, and the maximum on each circle is attained only at
$\theta=0$. Thus the sign of $h_B'$ determines all interior critical points.

For $B>B_*$ the Hessian at the crest has
eigenvalues $h_B''(r_B)$ and $-h_B(r_B)/r_B^2$, both strictly negative.
At $(1,0)$ the surface rises as we move inward along the radius
and falls as we move along the rim. The assertions at the opposite
points follow by oddness. We prove the sharpness of \eqref{sharp}
in the next subsection.
\end{proof}

\subsection{The limiting shape of the crest}\label{sec:edge}

We obtain the correction to the limiting cubic by subtracting
the values of $h_B'''$ at two distances from the rim.

\begin{lemma}\label{singularity}
Uniformly for $B$ near $B_*$ and $0<s\le t$ as $t\downarrow0$,
\begin{equation}\label{third}
\begin{aligned}
 h_B'''(1-s)&=\frac{\lambda(B)}{\pi}\log\frac1s+O(1),\\
 h_B'''(1-s)-h_B'''(1-t)
     &=\frac{\lambda(B)}{\pi}\log\frac ts
                      +O\left(t\log\frac1t\right).
\end{aligned}
\end{equation}
\end{lemma}

\begin{proof}
The extension of $v-1$ by zero outside $\mathbb B^4$ is Lipschitz,
locally uniformly in $B$. We transfer one derivative from the kernel
to the density. The convolution has modulus of continuity $O(s\log(1/s))$
by the estimate in Section~\ref{sec:lift}. For constant density,
we put $r=1-s$ in \eqref{chord} and differentiate in the inward distance $s$.
This gives
\[
 \frac{d}{ds}\left[\frac1{1-s}\int_0^1 K(1-s,t)t^2\dd t\right]
 =\frac2\pi\int_0^1
      \frac{(1-u^2)^{3/2}}{\sqrt{u^2+s(2-s)/(1-s)^2}}\dd u .
\]
With numerator one the integral equals $\frac12\log((2-s)/s)$.
After subtraction the numerator is $O(u^2)$. Since
$s(2-s)/(1-s)^2=O(s)$, the error in replacing the denominator by $u$ is
at most a constant times
\[
 \int_0^{\sqrt s}u\dd u+s\int_{\sqrt s}^1\frac{\dd u}{u}
                        =O(s\log(1/s)).
\]
We add the contribution of $v-1$ and multiply the potential by $1-s$.
By the product rule,
\[
 \frac{d}{ds}\int_0^1 K(1-s,t)v(t)t^2\dd t
       -\frac1\pi\log\frac1s
\]
has a finite limit with error $O(s\log(1/s))$.
Here the undifferentiated potential has the same modulus of continuity,
as does $v''$ by \eqref{robin}. Differentiating the formula just before
\eqref{curvature} gives
\[
 h_B'''(1-s)=-v''(1-s)+Bh_B'(1-s)
 +\lambda(B)\frac{d}{ds}\int_0^1 K(1-s,t)v(t)t^2\dd t .
\]
Hence $h_B'''(1-s)-(\lambda(B)/\pi)\log(1/s)$ has a bounded limit with
the same error. Subtracting the formulas
at $s$ and $t$ proves \eqref{third}.
\end{proof}

\begin{proof}[Proof of \eqref{edge}--\eqref{profile}]
Integrating the first estimate in Lemma~\ref{singularity}, we obtain
\begin{equation}\label{second-edge}
 h_B''(1-s)=C(B)-\frac{\lambda(B)}{\pi}s\log\frac1s+O(s)
\end{equation}
uniformly for $B$ near $B_*$. Integrating twice more and using
$h_B'(1)=0$ and $h_B(1)=1$ gives \eqref{edge}.

Let $B\downarrow B_*$. By Lemma~\ref{monotone}, $h_B$ converges uniformly
to $h_{B_*}$. Since $h_{B_*}$ attains its maximum only at $1$,
we have $d_B\to0$. The slope vanishes both at the crest and at
the rim, so the average of $h_B''$ between them is zero.
Averaging \eqref{second-edge} over $0<s<d_B$, we obtain
\begin{equation}\label{balance-edge}
 C(B)=\frac{\lambda(B)}{2\pi}d_B\log\frac1{d_B}+O(d_B).
\end{equation}
Since $C(B)\sim C'(B_*)(B-B_*)$, taking logarithms in the last relation gives
$\log(1/d_B)\sim|\log(B-B_*)|$. Substitution into \eqref{balance-edge}
yields \eqref{detachment}.

To obtain the next term, we compare $h_B'''$ at distances $d_B x$ and $d_B$
in \eqref{third}, reversing the order if $x>1$. Integration from $0$
to $x$ gives the following expansion, with the error uniform
on each compact subinterval of $[0,\infty)$.
\[
 h_B''(1-d_Bx)=C(B)-d_Bx h_B'''(1-d_B)
  -\frac{\lambda(B)d_B}{\pi}x(1-\log x)
  +O\!\left(d_B^2\log\frac1{d_B}\right).
\]
Here $x\log x$ is zero at $x=0$. We integrate from $0$ to $1$
and use $\int_0^1 x(1-\log x)\dd x=3/4$. Since the left-hand side
has integral zero, we obtain
\[
 d_Bh_B'''(1-d_B)=2C(B)-\frac{3\lambda(B)d_B}{2\pi}
                         +O\!\left(d_B^2\log\frac1{d_B}\right).
\]
Substituting back and dividing by $C(B)$, we obtain
\[
 \frac{h_B''(1-d_Bx)}{C(B)}
 =1-2x+\frac{\lambda(B)d_B}{2\pi C(B)}x(1+2\log x)+O(d_B).
\]
By \eqref{balance-edge} the coefficient of $x(1+2\log x)$ is
$1/\log(1/d_B)+O(1/\log^2(1/d_B))$. Since
$[x^3(\log x-1/3)/3]''=x(1+2\log x)$, two integrations from zero,
with $h_B(1)=1$ and $h_B'(1)=0$, give \eqref{profile} in $C^2$
on each compact subinterval of $[0,\infty)$. At $x=1$ this gives
$[h_B(r_B)-1]/[C(B)d_B^2]\to1/6$. Moreover, $h_B''(1-d_Bx)/C(B)$
converges uniformly to $1-2x$ on $[0,1]$, so its zero $(1-s_B)/d_B$
tends to $1/2$. This proves the sharpness of \eqref{sharp}.
\end{proof}

\section{The critical Bond number to seven decimal places}\label{sec:rim}

We justify \eqref{numerical} by proving that
\begin{equation}\label{enclosure}
 4.63461670<B_*<4.63461675 .
\end{equation}
By Proposition~\ref{cross} we need only check the signs of $C(B)$ at
the endpoints. We write \eqref{curvature} in terms of the wave height.
Substituting $u(r,\theta)=h_B(r)\cos\theta$ into $-\Delta u+Bu=\lambda(B)\K u$ gives
\[
 -h_B''(r)-\frac{h_B'(r)}r+\left(\frac1{r^2}+B\right)h_B(r)
     =\lambda(B)\int_0^1 K(r,s)h_B(s)\,s\dd s,\qquad 0<r<1 .
\]
Here the term $h_B(r)/r^2$ comes from $-\partial_\theta^2\cos\theta=\cos\theta$.
Letting $r\uparrow1$ and using $h_B'(1)=0$, $h_B(1)=1$, we find
\[
 C(B)=h_B''(1)=1+B-\lambda(B)\int_0^1 K(1,s)h_B(s)\,s\dd s .
\]
The integral is the potential at $(1,0)$ on the rim.
Since $h_B(s)s=v(s)s^2$, it is exactly the integral in \eqref{curvature}.
Recall from Section~\ref{sec:lift} that
\[
 K(1,s)=\frac1\pi\int_0^\pi
       \frac{\cos\theta}{\sqrt{1+s^2-2s\cos\theta}}\dd\theta,
       \qquad 0\le s<1.
\]
We can therefore estimate $h_B''(1)$ by integrating a trial polynomial
in place of $h_B$. This avoids taking two derivatives of the approximation.

\subsection{The choice of polynomials}
Miles \cite{Miles} used weighted Jacobi polynomials for a circular
opening without surface tension. We normalize the first-mode polynomials
of \cite[Section~4.1]{WTHO} to equal one at the rim and take successive
differences. More precisely, let
\[
 R_j(r)=\frac1{j!\,r}
 \left.\frac{\dd^j}{\dd x^j}\big[x^{j+1}(x-1)^j\big]\right|_{x=r^2},
 \qquad w_0(r)=r,\qquad w_j=R_j-R_{j-1}\quad(j\ge1).
\]
We set $R_j(0)=0$ by continuity. For example, $R_0=r$, $R_1=3r^3-2r$ and $w_1=3r(r^2-1)$.
Each $R_j$ is $r$ times a polynomial of degree $j$ in $r^2$.
Expansion at $x=1$ gives $R_j(1)=1$ and
$R_j'(1)=2(j+1)^2-1$. Thus $w_0(1)=1$ and $w_j(1)=0$ for $j\ge1$.

In $M(R_i,R_j)$ we put $x=r^2$ and integrate by parts $j$ times.
All boundary terms vanish. For $i<j$ the integral is zero,
whereas for $i=j$ the leading coefficient of $R_j/r$ gives
\[
 M(R_j,R_j)=\frac12\binom{2j+1}{j}
               \int_0^1 x^{j+1}(1-x)^j\dd x=\frac1{4j+4}.
\]
For $i\le j$ another integration by parts gives
\[
 E(R_i,R_j)=R_i'(1)-
 M\left(R_i''+\frac{R_i'}r-\frac{R_i}{r^2},R_j\right)=R_i'(1).
\]
Here the first argument of $M$ is a linear combination of
$R_0,\ldots,R_{i-1}$ and vanishes when $i=0$. Taking differences in
both indices gives $E(w_i,w_j)=0$ for $i\ne j$, $E(w_0,w_0)=1$ and
$E(w_j,w_j)=4j+2$ for $j\ge1$.

By the density argument following \eqref{lift}, every amplitude
of finite energy has an expansion $g=\sum_{j=0}^\infty g_jw_j$
converging in the energy norm. In particular,
\begin{equation}\label{coefficients}
 g(1)=g_0,\quad
 E(g,g)=g_0^2+\sum_{j=1}^\infty (4j+2)g_j^2,\quad
 M(g,g)=\sum_{j=0}^\infty\frac{(g_j-g_{j+1})^2}{4(j+1)} .
\end{equation}

Recall that $M(h,Kg)=\int_0^1\!\int_0^1 K(r,s)h(r)g(s)rs\dd s\dd r$.
We now prove the following formulas (cf.\ \cite[Section~4.1 and Appendix~B]{WTHO}).
\begin{align}
 k_{ij}&=\pi M(R_i,KR_j)
 =\frac{4}{(4(i+j+2)^2-1)(1-4(i-j)^2)},\label{eq:rim-k}\\
 \pi\int_0^1 K(1,s)R_j(s)\,s\dd s&=\frac{2}{(2j+1)(2j+3)} .\label{eq:rim-trace}
\end{align}
To prove these identities, we integrate $R_j(r)\cos\theta$ along
a chord with unit normal $(\cos\varphi,\sin\varphi)$ and signed distance
$\cos\alpha$ from the origin. The chord integral equals
\[
       \cos\varphi\,\frac{\sin((2j+2)\alpha)}{j+1},
             \qquad 0\le\alpha\le\pi.
\]
Symmetry gives the angular factor. For $\varphi=0$ divide the chord
integral by its length $2\sin\alpha$. The result is a polynomial
in $\cos\alpha$ of degree at most $2j+1$ with value one at $\alpha=0$
by continuity. With weight $\sin^2\alpha\dd\alpha$ on $[0,\pi]$ it
is orthogonal to every polynomial of lower degree in $\cos\alpha$.
This follows by integration over the disk and the orthogonality of
$R_j$ to $R_0,\ldots,R_{j-1}$. These properties determine the polynomial.
By the sine addition formula and orthogonality of the sines, the
polynomial $\sin((2j+2)\alpha)/((2j+2)\sin\alpha)$ has these properties.

In polar coordinates about $x$, the potential at $x$ is $1/(4\pi)$
times the integral over all normal angles $0\le\varphi\le 2\pi$ of the
chord integrals through $x$. Each ray is counted twice. Hence
\[
 \begin{aligned}
 k_{ij}&=\frac1{4(i+1)(j+1)}\int_0^\pi
  \sin((2i+2)\alpha)\sin((2j+2)\alpha)\sin\alpha\dd\alpha,\\
 \pi\int_0^1 K(1,s)R_j(s)\,s\dd s&=\frac1{2(j+1)}\int_0^\pi
                 \cos\alpha\sin((2j+2)\alpha)\dd\alpha .
 \end{aligned}
\]
The product-to-sum formulas give \eqref{eq:rim-k} and \eqref{eq:rim-trace}.

Subtracting two consecutive rows of \eqref{eq:rim-k} gives, for $0\le j\le i-2$,
\begin{equation}\label{kernel-diff}
 k_{ij}-k_{i-1,j}=\frac{i+1/2}
 {[(i-1/2)^2-(j+1)^2][(i+1/2)^2-(j+1)^2][(i+3/2)^2-(j+1)^2]} .
\end{equation}
In this range the difference is positive and increases with $j$. It decreases
with $i$ since each factor in the denominator increases even
after we divide the middle factor by $i+1/2$.

\subsection{The two endpoint estimates}
We take $B=4.63461670$ or $4.63461675$ and regard all terminating
decimals as exact rational numbers. Let $g$ be a finite linear
combination of the polynomials $w_j$ with $g(1)=1$.

\smallskip\noindent\textit{The trial eigenvalue.}
For fixed $B$ and $g$, we define $\zeta$ by dividing the
Rayleigh quotient of $g(r)\cos\theta$ by $\pi$. By \eqref{quotient},
\begin{equation}\label{rt}
 \zeta=\frac{E(g,g)+BM(g,g)}{\pi M(g,Kg)},
 \qquad \pi\zeta\ge\lambda(B).
\end{equation}
We approximate the curvature $C(B)$ by substituting $g$ and $\pi\zeta$ in the identity at the rim.
We denote the resulting approximation by $C_g(B)$, which need not equal $g''(1)$. Thus
\[
 C_g(B)=1+B-\pi\zeta\int_0^1 K(1,s)g(s)\,s\dd s .
\]
Here $\pi$ cancels the factor $1/\pi$ in $K(1,s)$. For example, if $g(s)=s=R_0(s)$,
then $E(g,g)=1$, $M(g,g)=1/4$ and $\pi M(g,Kg)=4/15$ by \eqref{eq:rim-k}.
Thus $\zeta=\tfrac{15}{4}(1+B/4)$, and \eqref{eq:rim-trace} with $j=0$ gives
$\pi\int_0^1 K(1,s)s^2\dd s=2/3$. Hence $C_g(B)=1+B-2\zeta/3$.

\smallskip\noindent\textit{The residual.}
The exact profile satisfies $E(z,h_B)+BM(z,h_B)=\lambda(B)M(z,Kh_B)$
for every $z$ of finite energy. Testing the trial pair $(\pi\zeta,g)$
against $w_i$ gives the residual
\[
 \rho_i=E(w_i,g)+BM(w_i,g)-\pi\zeta M(w_i,Kg),\qquad i\ge1.
\]
If $z(1)=0$, its expansion in the $w_i$ starts at $i=1$.
By \eqref{coefficients},
\[
 E(z,g)+BM(z,g)-\pi\zeta M(z,Kg)
 =\sum_{i=1}^\infty \frac{E(z,w_i)}{4i+2}\rho_i .
\]

\smallskip\noindent\textit{The trial polynomial.}
At both endpoints we take the same polynomial $g=\sum_{i=0}^{13}g_iw_i$,
with $g_i=0$ for $i>13$ and
\[
\begin{aligned}
10^{10}(g_0,\ldots,g_{13})={}&
 (10000000000,-2179566651,289307177,7237323,\\
 &\quad 2878365,752798,263597,108674,50424,\\
 &\quad 25581,13922,8019,4841,3038).
\end{aligned}
\]
To choose $g$, we took $B=4.63461675$ and used $7.21754147195$
as a preliminary estimate of $\lambda(B)/\pi$. With this value in place
of $\zeta$, we solved $\rho_i=0$ for $1\le i\le13$ with $g_0=1$
and rounded the solution. In the proof we use the displayed integers
and compute $\zeta$ from \eqref{rt} separately at each endpoint.

Since $w_0=R_0$ and $w_i=R_i-R_{i-1}$ for $i\ge1$, we have
$g=\sum_{i=0}^{13}(g_i-g_{i+1})R_i$ with $g_{14}=0$.
Substitution in \eqref{coefficients}--\eqref{eq:rim-trace} gives
\[
 \begin{aligned}
 \zeta&=\frac{\displaystyle
 1+\sum_{i=1}^{13}(4i+2)g_i^2+B\sum_{i=0}^{13}\frac{(g_i-g_{i+1})^2}{4(i+1)}}
 {\displaystyle\sum_{i,j=0}^{13}k_{ij}(g_i-g_{i+1})(g_j-g_{j+1})},\\
 C_g(B)&=1+B-\zeta\sum_{i=0}^{13}\frac{2(g_i-g_{i+1})}{(2i+1)(2i+3)} .
 \end{aligned}
\]
Both expressions are rational. At both endpoints $7.2175414<\zeta<7.2175415$.
Using the exact fraction for $\zeta$, we obtain
\[
 \begin{aligned}
 -8.1&<10^9 C_g(B)<-8
                         &&(B=4.63461670),\\
  6.9&<10^9 C_g(B)<7
                         &&(B=4.63461675).
 \end{aligned}
\]
For $i\ge1$ the residual is
\[
 \rho_i=(4i+2)g_i+\frac B4\left(\frac{g_i-g_{i+1}}{i+1}
                    -\frac{g_{i-1}-g_i}{i}\right)
           -\zeta\sum_{j=0}^{13}(k_{ij}-k_{i-1,j})(g_j-g_{j+1}).
\]
Substitution at either endpoint gives
\[
 \begin{aligned}
 \sum_{i=1}^{13}\frac{\rho_i^2}{4i+2}&<
                    (0.75\cdot10^{-9})^2,\\
 |\rho_{14}|+\zeta\sum_{j=0}^{13}|k_{14,j}(g_j-g_{j+1})|&<66\cdot10^{-6},\\
 \max\left\{|\rho_{14}|,\ \zeta\sum_{j=0}^{13}(k_{15,j}-k_{14,j})|g_j-g_{j+1}|\right\}
                &<13\cdot10^{-6}.
 \end{aligned}
\]
For $j\le13$ the positive differences $k_{ij}-k_{i-1,j}$ form a decreasing
sequence for $i\ge15$ with sum $|k_{14,j}|$. Thus the last two inequalities
bound the sum and maximum of $|\rho_i|$ over $i\ge14$. Since $4i+2\ge58$
for these indices, we obtain
\begin{equation}\label{smallres}
 \sum_{i=14}^\infty|\rho_i|<66\cdot10^{-6},\qquad
 \sum_{i=1}^\infty\frac{\rho_i^2}{4i+2}<(0.75\cdot10^{-9})^2+
             \frac{13\cdot66\cdot10^{-12}}{58}<15\cdot10^{-12}.
\end{equation}

\smallskip\noindent\textit{The error in the curvature.}
For $z(1)=0$, Cauchy--Schwarz, \eqref{coefficients} and
\eqref{smallres} give
\[
 |E(z,g)+BM(z,g)-\pi\zeta M(z,Kg)|
 \le \sqrt{E(z,z)}\left(\sum_{i=1}^\infty\frac{\rho_i^2}{4i+2}\right)^{1/2}
 \le\sqrt{15\,E(z,z)}\,10^{-6}.
\]
Since $3\pi\zeta/8-B<4$, Lemmas~\ref{gaps} and~\ref{bounds} give
\[
 E(z,z)+BM(z,z)-\pi\zeta M(z,Kz)
 \ge E(z,z)-4M(z,z)\ge\tfrac9{13}E(z,z).
\]
On the subspace $z(1)=0$, the left side of \eqref{dual-eq} defines an inner product
with norm equivalent to $\sqrt{E(z,z)}$. We apply \eqref{dual} with $w(s)=z(s)/s$.
Then $w(s)s^2=z(s)s$ and $\|w'\|^2=E(z,z)$ by \eqref{lift}.
Thus the right side has absolute value at most $2\sqrt{E(z,z)}/(3\sqrt6)$.

By the Riesz representation theorem, there is a unique $p$ with $p(1)=0$ such that
\begin{equation}\label{dual-eq}
 E(p,z)+BM(p,z)-\pi\zeta M(p,Kz)=\pi\int_0^1 K(1,s)z(s)\,s\dd s\qquad(z(1)=0).
\end{equation}
Taking $z=p$ gives $\sqrt{E(p,p)}\le26/(27\sqrt6)<0.4$.
By \eqref{coefficients}, $p=\sum_{i=1}^\infty p_iw_i$ with
$p_i=E(p,w_i)/(4i+2)$. Since $g(1)=h_B(1)=1$, we may take
$z=g-h_B$ in \eqref{dual-eq}. The residual expansion and the
equation for $h_B$ give
\[
 \pi\int_0^1 K(1,s)\big(g(s)-h_B(s)\big)s\dd s
       =\sum_{i=1}^\infty p_i\rho_i+(\pi\zeta-\lambda(B))M(p,Kh_B).
\]
Subtracting the approximate curvature from $C(B)$ now gives
\begin{equation}\label{ritz-curve}
\begin{aligned}
 C(B)-C_g(B)
 &=\zeta\sum_{i=1}^\infty p_i\rho_i\\
 &\quad+(\zeta-\lambda(B)/\pi)
       \left(\pi\int_0^1 K(1,s)h_B(s)\,s\dd s+\pi\zeta M(p,Kh_B)\right).
\end{aligned}
\end{equation}

We first estimate the second term on the right.
For every $z$ with $z(1)=0$, the two bounds above give
\[
 \begin{aligned}
 &2\big[E(z,g)+BM(z,g)-\pi\zeta M(z,Kg)\big]\\
 &\qquad-\big[E(z,z)+BM(z,z)-\pi\zeta M(z,Kz)\big]\\
 &\quad\le 2\sqrt{15\,E(z,z)}\,10^{-6}-\tfrac9{13}E(z,z)
 \le \tfrac{13}9\cdot15\cdot10^{-12}.
 \end{aligned}
\]
The last inequality follows by completing the square.
For $z=g-h_B$ the mixed terms cancel. By \eqref{rt} and the equation
for $h_B$, the left side equals $(\pi\zeta-\lambda(B))M(h_B,Kh_B)$.
By Proposition~\ref{unimodal}, $h_B(r)\ge r$. Positivity of the
angular kernel gives $\pi M(h_B,Kh_B)\ge k_{00}=4/15$. Hence
$0\le\zeta-\lambda(B)/\pi\le(65/12)\cdot15\cdot10^{-12}$.
Also, $0<\pi\int_0^1 K(1,s)h_B(s)\,s\dd s<1$. If $C(B)\le0$,
the upper bound follows from \eqref{lift} and \eqref{rim-upper}.
If $C(B)>0$, the same bound follows from \eqref{curvature} and
$\pi(1+B)/\lambda(B)<1$ by \eqref{lambda-bounds}.
Using $M(h_B,h_B)\le1/2$ from the proof of Proposition~\ref{cross}, we obtain
\[
 \zeta\pi|M(p,Kh_B)|\le 3\pi\sqrt{M(p,p)M(h_B,h_B)}
                 \le3\pi(0.4)/\sqrt{26}<1 .
\]
Thus the second term in \eqref{ritz-curve} is bounded in absolute
value by $11\cdot15\cdot10^{-12}$.

\smallskip\noindent\textit{The remaining sum.}
By \eqref{coefficients} and $\sqrt{E(p,p)}<0.4$, $|p_j|<1/6$ for $j\ge1$
and $|p_j|<1/11$ for $j\ge5$. We improve the latter bound for $j\ge14$
by testing \eqref{dual-eq} with $w_i$. For $i\ge n\ge8$,
\[
 (4i+2)p_i=-\frac8{(2i-1)(2i+1)(2i+3)}
             -B M(w_i,p)+\zeta\pi M(w_i,Kp).
\]
By \eqref{eq:rim-trace} the first term has absolute value at most $i^{-3}$.
In $M(w_i,p)$ only $p_{i-1},p_i,p_{i+1}$ occur. The absolute values of their
coefficients sum to $1/(2i)+1/(2i+2)\le1/i$.
For the last term we use $\pi M(w_i,KR_j)=k_{ij}-k_{i-1,j}$.
By \eqref{kernel-diff} this difference is positive and increases with
$j$ for $0\le j\le n-4$. Thus $\pi M(w_i,Kw_j)>0$ in this range.
Summing over $j$ and using $\sum_{j=0}^{n-4}w_j=R_{n-4}$, we obtain
\[
 \sum_{j=0}^{n-4}\pi M(w_i,Kw_j)=k_{i,n-4}-k_{i-1,n-4}
      \le k_{n,n-4}-k_{n-1,n-4}.
\]
For fixed $i\ge0$, each positive value of $|i-j|$ occurs at most twice.
Thus \eqref{eq:rim-k} gives
\[
 \sum_{j=0}^\infty|k_{ij}|
 \le\frac1{(i+1)^2}\left(1+2\sum_{j=1}^\infty\frac1{4j^2-1}\right)
 =\frac2{(i+1)^2}.
\]
The sum telescopes since $2/(4j^2-1)=1/(2j-1)-1/(2j+1)$.
Taking differences in both indices gives
$\sum_{j=0}^\infty|\pi M(w_i,Kw_j)|\le8/i^2$.
As $B<5$ and $\zeta<8$, we conclude that
\[
 \sup_{i\ge n}|p_i|\le
 \frac{n^{-3}+(4/3)(k_{n,n-4}-k_{n-1,n-4})+(5/n+64/n^2)\sup_{j\ge n-3}|p_j|}{4n}.
\]
Starting with $1/11$ and taking $n=8,11,14$ successively, we obtain
the bounds $1/200$, $1/7500$ and $9\cdot10^{-6}$, respectively.
We apply Cauchy--Schwarz to the first thirteen rows and \eqref{smallres}
to the remaining rows. It follows from \eqref{ritz-curve} that
\[
 \begin{aligned}
 |C(B)-C_g(B)|
 &<11\cdot15\cdot10^{-12}
    +\frac{29}4\big(0.4\cdot0.75\cdot10^{-9}+66\cdot9\cdot10^{-12}\big)\\
 &<6.7\cdot10^{-9}.
 \end{aligned}
\]
Hence $C(4.63461670)<0<C(4.63461675)$. By
Proposition~\ref{cross} we obtain \eqref{enclosure} and thus
$B_*=4.6346167\cdots$, as stated in \eqref{numerical}. This completes
the proof of Theorem~\ref{main}.\hfill$\square$

\section*{Disclosure on AI Use}
The authors used AI tools in the writing of this paper.
These tools were used, in particular, for generating the TikZ code for
the figures, checking the calculations, and proofreading the prose.

\end{document}